\documentclass[11pt,leqno]{article}
\usepackage{amsmath,amssymb,mathrsfs,amsthm,bm,ddag}

\usepackage[normalem]{ulem}
\usepackage{eucal}

\usepackage{ifpdf}
\usepackage[dvipdfmx]{graphicx}
\usepackage{xy}
\input{xy}
\xyoption{all}

\usepackage{hyperref}

\usepackage{threeparttable}

\usepackage{xspace}

\usepackage[geometry]{ifsym}

\usepackage{comment}

\makeatletter
\def\@seccntformat#1{\csname the#1\endcsname.\hspace{2ex}}

 \renewcommand{\subsection}%
  {\@startsection{subsection}%
  {2}%
  {\z@}%
  {2ex}
  {0ex}
  {\reset@font\normalsize\bfseries}}%

 \@addtoreset{equation}{subsection}

 \newcommand{\nsection}{\@startsection{section}{1}{\z@}%
     {-5ex}
     {1ex}
     {\reset@font\center\large\sc}}

 \renewenvironment{thebibliography}[1]
 {\nsection*{\refname\@mkboth{\refname}{\refname}}%
   \list{\@biblabel{\@arabic\c@enumiv}}%
   {\settowidth
   \labelwidth{\@biblabel{#1}}%
   \leftmargin
	\labelwidth
        \advance
	 \leftmargin
	 \labelsep
         \@openbib@code
         \usecounter{enumiv}%
         \let\p@enumiv\@empty
	 \parskip=0pt
	 \itemsep=1pt
	 \parsep=1pt
	 \itemindent=\z@
         \renewcommand\theenumiv{\@arabic\c@enumiv}}%
   	 \sloppy
   	 \clubpenalty4000
   	 \@clubpenalty\clubpenalty
   	 \widowpenalty4000%
   	 \footnotesize
   	 \sfcode`\.\@m}
  	 {\def\@noitemerr
    	 {\@latex@warning{Empty `thebibliography' environment}}%
   	 \endlist}

\makeatother

\newtheoremstyle{thm}
 {1em}
 {3pt}
 {\itshape}
 {}
 {\bf}
 {. ---}
 {0.5em}
 {}
\newtheoremstyle{dfn}
 {1em}
 {3pt}
 {}
 {}
 {\bf}
 {. {---}}
 {0.5em}
 {}

\swapnumbers
\theoremstyle{thm}
\newtheorem{thm}[subsection]{Theorem}
\newtheorem{lem}[subsection]{Lemma}
\newtheorem*{lem*}{Lemma}
\newtheorem{cor}[subsection]{Corollary}
\newtheorem*{cor*}{Corollary}

\newtheorem*{prop*}{Proposition}

\newtheorem*{conj*}{Conjecture}
\newtheorem*{thm*}{Theorem}

\theoremstyle{dfn}

\newtheorem*{dfn*}{Definition}

\newtheorem*{ex*}{Example}

\newtheorem*{rem*}{Remark}

\newcommand{\shom}{\mathop{\mc{H}om}\nolimits}

\usepackage{color}
\newenvironment{meta}{
\noindent \color{red}
\sffamily[}{\upshape]}

\usepackage{framed}
\definecolor{shadecolor}{gray}{0.80}
\specialcomment{test}%
     {\begin{shaded}
       \noindent\textcolor{red}{{\large\bf Personal comment}}\\
       }%
      {\end{shaded}}%
\excludecomment{test} 

\newsavebox{\circlebox}
\savebox{\circlebox}{\fontencoding{OMS}\selectfont\char13}
\newlength{\circleboxwdht}

\newcommand{\ul}[1]{\underline{#1}}

\newcommand{\Hom}{\mr{Hom}}

\newcommand{\Rshom}{\mr{R}\mc{H}\mr{om}}
\newcommand{\Gm}{\mb{G}_{\mr{m}}}
\newcommand{\Def}{\mr{DefRig}}
\newcommand{\Rig}{\mr{Rig}}

\newcommand{\Corr}{\mbf{Corr}}
\newcommand{\Cat}{\mbf{Cat}}
\newcommand{\Coh}{\mbf{Coh}}
\newcommand{\Sp}{\mbf{Sp}}

\begin{document}
\title{Open Lefschetz formula with coefficients for rigid spaces}
\author{Tomoyuki Abe and Hongjie Yu}
\maketitle

\begin{abstract}
 In this paper, we establish an open Lefschetz trace formula in the rigid analytic setting.
 For smooth rigid spaces, Mieda proved an open Lefschetz trace formula under the assumption that there are no “adic fixed points” on the boundary.
 Our main goal is to treat the case where fixed points occur on the boundary.
 To this end, we extend Mieda's formula to allow for nonconstant coefficients.
\end{abstract}

\section*{Introduction}
Lefschetz trace formula is one of the most important technical tools to relate global geometric objects and ``observable'' invariants.
For example, one of the common patterns in constructing a Galois representation with prescribed Frobenius eigenvalues is to construct a geometric object,
take the \'{e}tale cohomology to construct the Galois representation, and finally use Lefschetz trace formula to confirm that the Frobenius eigenvalues are what we expect.

Let $C$ be a smooth complete curve over a finite field $\mb{F}_q$.
Let $N_n$ be the number of $\ell$-adic local systems of rank $2$ on $C\otimes\mb{F}_{q^n}$.
Using his Langlands correspondence, Drinfeld showed that there exists numbers $\{\alpha_i,\beta_i\}_{i=1,\dots,d}$ such that $N_n=\sum_i\alpha_i\beta_i^n$.
This strongly suggests that there is a ``moduli space'' of local systems with some action $V$ and $N_n$ can be viewed as the number of the fixed point of $V^n$.
Deligne proposed a program to interpret this result in terms of the rigid moduli space of connections on the Raynaud generic fiber of a smooth lift of $C$ over $W(\mb{F}_q)$.
Our aim is to pursue this program.
In our forthcoming work, we construct such a moduli space as well as its endomorphism.
We must relate the trace of the action of $V$ on the cohomology and the number of fixed points.
However, there are reservations for the use of Lefschetz trace formula.
The moduli space is {\em not} proper, and the local contribution appearing in the Lefschetz trace formula is notoriously hard to compute.
Nevertheless, we can show the following theorem.
Here, we fix an algebraically closed complete non-archimedean field $k$ of characteristic $0$ with residue characteristic $p>0$,
and a prime $\ell$ different from $p$.

\begin{thm*}
 Let $X$ be a quasi-compact rigid space over $k$,
 and let $f\colon X\to X$ be an {\em \'etale} endomorphism.
 We assume the following two geometric conditions hold:
 \begin{enumerate}
  \item $(X,(\mr{id},f))$ satisfies the Mieda condition, which roughly says that for any adic boundary point $x$, we have $f(x)\neq x$
	{\normalfont(}cf.\ {\normalfont\ref{Miedacond}} for the precise definition{\normalfont)};

  \item For each $x\in\mr{Fix}(f)(k)$, $1$ is not an eigenvalue of $\mr{d}f_x$ on the tangent space $\mr{T}_{x/X}$.
 \end{enumerate}
 Assume we are given $\mc{F}\in D^\mr{b}_{\mr{zc}}(X,\mb{Q}_{\ell})$ and an $f$-cohomological correspondence $\alpha\colon\mc{F}\to f^!\mc{F}\cong f^*\mc{F}$.
 Then $\operatorname{Fix}(f)$ is finite \'etale over $k$, and for every Zariski open subspace $W\subseteq X$ such that $f^{-1}(W)=W$, we have an equality in $\mb{Q}_{\ell}$
 \begin{equation*}
  \sum_i(-1)^i\mr{Tr}\bigl((f|_W)_!;\mr{H}_{\mr{c}}^i(W,\mc{F})\bigr)
   =\sum_{x\in\mr{Fix}(f|_W)}\mr{Tr}(\alpha_x;\mc{F}_x).
 \end{equation*}
 In particular, if we take $\mc{F}=\mb{Q}_{\ell}$ and $\alpha$ to be the canonical isomorphism, the last number is equal to $\#\mr{Fix}(f|_W)$.
\end{thm*}

The proof will be given at the very end of this paper \ref{proofmain}.
There are two main difficulties in the proof.
First difficulty is that the rigid space is not assumed to be proper.
Mieda faced a similar problem in his study of Langlands program, and he proved an open Lefschetz trace formula for adic spaces.
He observed that, unlike the scheme case, open Lefschetz trace formula {\em fails} in the rigid situation.
He explains this deficit as the appearance of fixed point at boundary as an adic space, and he proved the open Lefschetz trace formula
in the situation where there is no fixed adic boundary point.
Unfortunately, his open Lefschetz formula cannot be applied directly in our situation because we {\em do} have fixed points in the boundary.
However, by the aid of the 6-functor formalism of Zariski-constructible sheaves by Bhatt and Hansen, we may generalize Mieda's formula.
Lefschetz trace formula is interpreted conceptually by Lu and Zheng using the categorical trace \cite{LZ}, and we use their interpretation systematically,
which clarifies the argument significantly.

This enables us to compute the trace of the correspondence action in terms of local contributions.
However, the second difficulty we face is that computations of the local factor is notoriously hard in general.
We carry out the computation using the condition on the action of the tangent space.
In the scheme case, under this geometric assumption, we can compute the local contribution very easily.
We mimic this argument in the rigid case.
Even though the argument is essentially parallel to that of \cite{V2}, the proof appear to be clearer thanks to the interpretation of Lu and Zheng yet another time.
With some small trick, the theorem follows.

Let us end with reviewing the organization of the paper.
In \S\ref{sec1}, we prove some technical results for the \'{e}tale cohomology of adic spaces.
In particular, we show that projection formula holds for any {\em unbounded} complexes.
In \S\ref{sec2}, we show that Zariski-constructible and finite Tor-dimensional complexes are dualisable in the category of cohomological correspondences.
This allows us to use the categorical trace formalism to establish Lefschetz trace formula.
In \S\ref{sec3}, we generalize Mieda's open Lefschetz formula.
In \S\ref{sec4}, we prove the rigid-version of Varshavsky's computation of local Lefschetz contribution, and end the paper by giving a proof of the main theorem above.

\subsection*{AI disclosure}\mbox{}\\
The first draft of this paper, which we wrote around September 2026, was prepared entirely without the use of AI.
During the subsequent preparation of the manuscript, we made limited use of AI.
Its most significant contribution was to the formulations in \ref{defcatdef}.
The original argument in the draft closely followed that of \cite{V}.
However, we were fairly confident that it could be reformulated within the framework of Lu–Zheng's formalism.
Given the time constraints arising from recent circumstances, we asked OpenAI's ChatGPT (Astra 6.1) for a possible formulation, and it suggested the one adopted in this paper.
We also used ChatGPT to check the proofs.
It suggested several simplifications as well as some natural strengthenings of the results presented here, but we chose not to incorporate them.

\subsection*{Achnowledgments}\mbox{}\\
We wish to thank W. Zheng for drawing our attention to \cite{V} in connection with our problem.
We also thank T. Zhou.
In the first version of \cite{Z}, the construction of the functor $\mr{sp}$ was done for a closed immersion for smooth rigid spaces.
At our request, he undertook without hesitation the task of extending the construction to a more general setting.
Without his help, this paper would have been less well organized.
T.A. wishes to thank K. Fujiwara for inspiring discussions.

T.A. was supported by JSPS KAKENHI Grant Numbers 23K20202, 25K24618, 26H01993.
He also received access to ChatGPT through OpenAI's ChatGPT for Academic Researchers program.
H.Y. was partially supported by the National Key R\&D Program of China (Grant Number 2024YFA1014700)

\subsection*{Conventions and Notations}\mbox{}\\
We put $\Lambda=\mb{Z}/n$.
If $S$ is a pseudo-adic space, we denote the derived category $D(S,\Lambda)$ of $\Lambda$-complexes on $S$ by $D(S)$, and assume that $n$ is invertible in $\mc{O}^+_{\ul{S}}$.
For an adic space $X$, we denote by $D^{(\mr{b})}(X)$ the full subcategory of $D(X)$ spanned by {\em locally} bounded complexes.
We make very light use of $\infty$-categories.
The derived $\infty$-category is denoted by $\mc{D}(S,\Lambda)$ or $\mc{D}(S)$.
In section \ref{sec1}, we may treat more general coefficients, but since we wish to use the results of Bhatt-Hansen in the following sections,
we decided to keep this assumption throughout.

By a rigid space over a non-archimedean field $k$, we mean an adic space locally of finite type over $(k,k^{\circ})$.
For an affinoid $k$-algebra $A$, we denote $\mr{Spa}(A,A^{\circ})$ simply by $\mr{Spa}(A)$.

\section{Some technical results}
\label{sec1}
\subsection{}
\label{topoihom}
Let $T$ be a topos.
Because $\mc{D}(T)=\mc{D}(T,\Lambda)$ is a closed symmetric monoidal $\infty$-category, we have the canonical morphism
\begin{equation*}
 \Rshom(\mc{F},\mc{F}')\otimes^{\mr{L}}\Rshom(\mc{G},\mc{G}')
  \rightarrow
  \Rshom\bigl(\mc{F}\otimes^{\mr{L}}\mc{G},\mc{F}'\otimes^{\mr{L}}\mc{G}'\bigr)
\end{equation*}
for $\mc{F},\mc{F}',\mc{G},\mc{G}'\in\mc{D}(T)$.

Now, assume we ar given a morphism of topoi $f\colon S\rightarrow T$.
Since the pullback $f^*$ is monoidal, we have the canonical morphism $\mr{R}f_*\mc{F}\otimes^{\mr{L}}\mr{R}f_*\mc{G}\rightarrow\mr{R}f_*(\mc{F}\otimes^{\mr{L}}\mc{G})$.
Using this, we have the morphisms
$\mr{R}f_*\Rshom(\mc{F},\mc{G})\otimes^{\mr{L}}\mr{R}f_*\mc{F}\rightarrow\mr{R}f_*\bigl(\Rshom(\mc{F},\mc{G})\otimes^{\mr{L}}\mc{F}\bigr)\rightarrow\mr{R}f_*\mc{F}$.
By taking the adjoin, we have the morphism
\begin{equation*}
 \mr{R}f_*\Rshom(\mc{F},\mc{G})\rightarrow\Rshom\bigl(\mr{R}f_*\mc{F},\mr{R}f_*\mc{G}\bigr).
\end{equation*}
By construction, the following diagram commutes:
\begin{equation}
 \label{commpushhom}
 \xymatrix@C=50pt{
  \mr{R}f_*\Rshom(\mc{F},\mc{G})\otimes^{\mr{L}}\mr{R}f_*\mc{F}\ar[r]\ar[d]&
  \Rshom\bigl(\mr{R}f_*\mc{F},\mr{R}f_*\mc{G}\bigr)\otimes^{\mr{L}}\mr{R}f_*\mc{F}\ar[d]\\
 \mr{R}f_*\bigl(\Rshom(\mc{F},\mc{G})\otimes^{\mr{L}}\mc{F}\bigr)\ar[r]&
  \mr{R}f_*\mc{G}.
  }
\end{equation}
Similarly, we also have the morphism
\begin{equation*}
 f^*\Rshom(\mc{F}',\mc{G}')\rightarrow\Rshom\bigl(f^*\mc{F}',f^*\mc{G}'\bigr).
\end{equation*}

\subsection{}
Let $X$, $Y$, $S$ be pseudo-adic spaces and assume $X$, $Y$ are over $S$.
Let $p_X\colon X\times_S Y\rightarrow X$ be the first projection, and similarly for $p_Y$.
We define
\begin{equation*}
 (-)\boxtimes_S(-):=
  p_X^*(-)\otimes^{\mr{L}} p_Y^*(-)\colon
  D(X)\times D(Y)\rightarrow D(X\times_SY).
\end{equation*}
When $S=\mr{Spa}(k)$, we denote $\boxtimes_S$ simply by $\boxtimes$.

Let $f\colon X\rightarrow X'$, $g\colon Y\rightarrow Y'$ be morphisms of pseudo-adic spaces.
We have the K\"{u}nneth morphism of functors $\mr{R}f_*(-)\boxtimes_S\mr{R}g_*(-)\rightarrow\mr{R}(f\times g)_*\bigl((-)\boxtimes_S(-)\bigr)$.
Let $\mc{F},\mc{F}'\in D(X)$ and $\mc{G},\mc{G}'\in D(Y)$.
By combining the functorialities in \ref{topoihom}, we also have the canonical morphism
\begin{equation*}
 \Rshom(\mc{F},\mc{F}')\boxtimes_S\Rshom(\mc{G},\mc{G}')
  \rightarrow
  \Rshom\bigl(\mc{F}\boxtimes_S\mc{G},\mc{F}'\boxtimes_S\mc{G}'\bigr)
\end{equation*}
By using the adjointness of $((-)^*,(-)_*)$ and the monoidality of $(-)^*$, we have the following compatibility:
\begin{equation}
 \label{commpushboxtime}
 \xymatrix@R=10pt{
  \mr{R}f_*\Rshom(\mc{F},\mc{F}')\boxtimes\mr{R}g_*\Rshom(\mc{G},\mc{G}')\ar[dd]\ar[r]&
  \Rshom\bigl(\mr{R}f_*\mc{F}\boxtimes\mr{R}g_*\mc{G},\mr{R}f_*\mc{F}'\boxtimes\mr{R}g_*\mc{G}'\bigr)\ar[d]\\
 &\Rshom\bigl(\mr{R}f_*\mc{F}\boxtimes\mr{R}g_*\mc{G},\mr{R}(f\times g)_*(\mc{F}'\boxtimes\mc{G}')\bigr)\\
 \mr{R}(f\times g)_*\bigl(\Rshom(\mc{F},\mc{F}')\boxtimes\Rshom(\mc{G},\mc{G}')\bigr)\ar[r]&
  \mr{R}(f\times g)_*\Rshom\bigl(\mc{F}\boxtimes\mc{G},\mc{F}'\boxtimes\mc{G}'\bigr).\ar[u]
  }
\end{equation}
Since this is just an abstract non-sense, we leave the verification to the reader.

\subsection{}
\label{commfillim}
The following lemma is well-known for bounded below complexes, but it also holds for unbounded complexes under mild conditions:
\begin{lem*}
 Let $X$, $Y$, $Z$ be quasi-compact quasi-separated pseudo-adic spaces which are finite dimensional and each residue field is of finite \'{e}tale cohomological dimension.
 Then the functor $\mr{R}\Gamma\colon\mc{D}(X)\rightarrow\mc{D}(\Lambda)$ of $\infty$-categories commutes with filtered colimits.
 Furthermore, if we are given a quasi-compact quasi-separated morphism $f\colon Y\rightarrow Z$,
 then $\mr{R}f_*\colon\mc{D}(Y)\rightarrow\mc{D}(Z)$ commutes with filtered colimits.
\end{lem*}
\begin{proof}
 Let $F\colon I\rightarrow\mc{D}(X)$ be a functor from a filtered category $I$.
 Since $X$ is finite dimensional, there exists $d$ such that $\mr{R}^i\Gamma(X,\mc{F})=0$ for any $i>d$ and any $\Lambda$-module $\mc{F}$ \cite[Cor 2.8.3]{Hbook}.
 Thus, for any integer $k$, the vertical morphisms of the following commutative diagram are isomorphic:
 \begin{equation*}
  \xymatrix{\indlim\mr{R}^k\Gamma F(i)\ar[r]^-{\star}\ar[d]_{\sim}&\mr{R}^k\Gamma\indlim F(i)\ar[d]^{\sim}\\
  \indlim\mr{R}^k\Gamma(\tau^{\geq k-d}F(i))\ar[r]^-{\star\star}&\mr{R}^k\Gamma\indlim(\tau^{\geq k-d}F(i)).
   }
 \end{equation*}
 We must show that $\star$ is an isomorphism.
 This is equivalent to showing that $\star\star$ is an isomorphism, but this follows by the quasi-compactness of $X$ (cf.\ \cite[Lem 2.3.13]{Hbook}).
 To show the last claim, it suffices to show that the canonical morphism $\indlim\mr{R}f_*G(i)\rightarrow\mr{R}f_*\indlim G(i)$
 is an isomorphism for a functor $G\colon I\rightarrow\mc{D}(Y)$.
 To check this, it suffices to show the isomorphism after taking $\mr{R}\Gamma(V,-)$ for any {\em quasi-compact} open pseudo-adic subspace $V$ of $Z$.
 The claim follows by using the first part twice.
\end{proof}

\subsection{}
We need to show the projection formula for unbounded complexes.

\begin{lem*}[Projection formula]
 Let $f\colon X\rightarrow Y$ be a morphism of pseudo-adic spaces which is of $+$-weakly finite type,
 separated, taut, and finite-dimensional.
 For $\mc{F}\in D(Y)$, $\mc{G}\in D(X)$, there is a canonical isomorphism
 \begin{equation*}
  \mc{F}\otimes^{\mr{L}}\mr{R}f_!(\mc{G})
   \cong
   \mr{R}f_!\bigl(f^*\mc{F}\otimes^{\mr{L}}\mc{G}\bigr).
 \end{equation*}
\end{lem*}
\begin{proof}
 First, let us assume that $f$ is proper.
 In this case, by adjunction, we have the canonical morphism $\mc{F}\otimes^{\mr{L}}\mr{R}f_*\mc{G}\rightarrow\mr{R}f_*(f^*\mc{F}\otimes^{\mr{L}}\mc{G})$.
 Let us show that this morphism is an isomorphism.
 We must check that the morphism is isomorphism for each stalk of $Y$.
 The proper base change theorem holds also for unbounded complex (cf.\ \cite[Prop 5.5.1]{Hbook}).
 Thus, we may assume that $Y$ is a geometric point (in the sense of \cite[Def 2.5.1]{Hbook}),
 namely $F\otimes^{\mr{L}}\mr{R}\Gamma(X,\mc{G})\cong\mr{R}\Gamma(X,F\otimes^{\mr{L}}\mc{G})$ for $F\in D(Y)\cong D(\Lambda)$.
 Since $\mc{D}(\Lambda)$ is generated by filtered colimit, direct sum and $\Lambda$,
 by Lemma \ref{commfillim}, it suffices to check that for $F=\Lambda$, which is obvious.
 
 Now, let us assume that $f=:j$ is an open immersion.
 In this case, we have the canonical morphism $j_!(j^*\mc{F}\otimes^{\mr{L}}\mc{G})\rightarrow\mc{F}\otimes^{\mr{L}}j_!\mc{G}$, and we may check easily that this is an isomorphism.
 For a general morphism $f$, we may factor as $X\xrightarrow{j}\overline{X}\xrightarrow{\overline{f}}Y$,
 where $j$ is an open immersion and $\overline{f}$ is proper by \cite[Cor 5.1.13]{Hbook}.
 We have sequence of isomorphisms
 \begin{equation*}
  \mc{F}\otimes^{\mr{L}}\mr{R}f_!(\mc{G})
   \cong
   \mc{F}\otimes^{\mr{L}}\mr{R}(\overline{f}\circ j)_!(\mc{G})
   \xrightarrow{\sim}
   \mr{R}\overline{f}_!\bigl(\overline{f}^*\mc{F}\otimes j_!\mc{G}\bigr)
   \xleftarrow{\sim}
   \mr{R}\overline{f}_!j_!\bigl(j^*\overline{f}^*\mc{F}\otimes\mc{G}\bigr)
   \cong
   \mr{R}f_!\bigl(f^*\mc{F}\otimes^{\mr{L}}\mc{G}\bigr).
 \end{equation*}
 It is standard to check that this isomorphism does not depend on the choice of the factorization.
\end{proof}

\subsection{}
\label{shripulpush}
Let $f\colon X\rightarrow S$ be a locally of +-weakly finite type morphism of analytic pseudo-adic spaces.
We further assume that $f$ is separated, taut and $\dim.\mr{tr}(f)<\infty$, Huber defined the functor $f_!\colon D(X)\rightarrow (Y)$ (cf.\ \cite[Thm 5.5.4]{Hbook}).
This functor admits a right adjoint $f^!\colon D(Y)\rightarrow D(X)$.
Indeed, in view of \cite[Thm 7.1.1]{Hbook}, $f_!$ commutes with arbitrary colimits because the family of functors
$\bigl\{\mr{Hom}_{D(Y)}(-,\mc{F})\bigr\}_{\mc{F}\in D^+(Y)}$ is conservative.
Now, $f_!$ can be enhanced to an $\infty$-functor, and $\mc{D}(X)$, $\mc{D}(Y)$ are presentable.
Thus by the adjunction functor theorem, $f_!$ admits a right adjoint, which we denote by $f^!$.
If we restrict $f^!$ to $D^+(Y)$, it coincides with $\mr{R}^+f^!$ in \cite[Thm 7.1.1]{Hbook}.

We put $\omega_{X/S}:=f^!\Lambda$ which is an object of $D^+(X)$.
Define the dual functor $\mb{D}_{X/S}:=\Rshom(-,\omega_{X/S})\colon D(X)^{\mr{op}}\rightarrow D(X)$.
Note that objects of $D^-(X)^{\mr{op}}$ lands in $D^+(X)$.

\subsection{}
\label{dualevcomp}
Let $f\colon X\rightarrow Y$ be a {\em proper} morphism of analytic pseudo-adic spaces such that $\dim.\mr{tr}(f)<\infty$.
Since $(\mr{R}f_*,f^!)$ is an adjoint pair,
we have the adjunction morphism $\mr{adj}_f\colon\mr{R}f_*f^!\mc{G}\rightarrow\mc{G}$ for $\mc{G}\in D^+(Y)$.
Using this morphism, for $\mc{F}\in D(X)$, we have the sequence of morphisms
\begin{equation*}
 \mr{R}f_*\Rshom(\mc{F},f^!\mc{G})\rightarrow\Rshom\bigl(\mr{R}f_*\mc{F},\mr{R}f_*f^!\mc{G}\bigr)
  \xrightarrow{\mr{adj}_f\circ}
  \Rshom\bigl(\mr{R}f_*\mc{F},\mc{G}\bigr).
\end{equation*}
The global section of this morphism over an open adic subspace $V$ of $Y$ is nothing but the morphism given by the adjoint pair $(\mr{R}(f|_V)_*,(f|_V)^!)$.
Thus, the morphism is an isomorphism.
In particular, if we take $\mc{G}=\omega_{Y/S}$, we have the isomorphism $\theta_f\colon\mr{R}f_*\mb{D}\mc{F}\xrightarrow{\sim}\mb{D}\mr{R}f_*\mc{F}$.
By the commutativity of the diagram (\ref{commpushhom}), the following diagram commutes:
\begin{equation*}
 \xymatrix@C=50pt{
  \mr{R}f_*\mb{D}(\mc{F})\otimes^{\mr{L}}\mr{R}f_*\mc{F}\ar[d]\ar[rr]^-{\theta_f\otimes\mr{id}}&&
  \mb{D}\mr{R}f_*\mc{F}\otimes^{\mr{L}}\mr{R}f_*\mc{F}\ar[d]\\
 \mr{R}f_*\bigl(\mb{D}(\mc{F})\otimes^{\mr{L}}\mc{F}\bigr)\ar[r]&
  \mr{R}f_*\omega_X\ar[r]^-{\mr{adj}_f}&
  \omega_Y.
  }
\end{equation*}

\begin{cor}
 \label{dualhompushcomp}
 Let $X$, $Y$, $S$ be a finite dimensional separated taut pseudo-adic space, and assume that $X$, $Y$ is $+$-weakly of finite over $S$.
 For $\mc{F}\in D(X)$, $\mc{G}\in D^+(Y)$, we have a canonical morphism $\rho\colon\mb{D}\mc{F}\boxtimes_S\mc{G}\rightarrow\Rshom(p_1^*\mc{F},p_2^!\mc{G})$.

 Now, let $f\colon X\rightarrow X'$, $g\colon Y\rightarrow Y'$ be morphisms of locally of +-weakly finite type, separated, and taut over $S$.
 Assume that {\em $f$ is proper}.
 Then the following diagram commutes:
 \begin{equation*}
  \xymatrix@C=70pt{
   \mr{R}f_*\mb{D}\mc{F}\boxtimes_S\mr{R}g_*\mc{G}\ar[r]^-{\rho\circ(\theta_f\boxtimes\mr{id})}\ar[d]&
   \Rshom(p_1^*\mr{R}f_*\mc{F},p_2^!\mr{R}g_*\mc{G})\\
  \mr{R}(f\times g)_*(\mb{D}\mc{F}\boxtimes_S\mc{G})\ar[r]^-{\mr{R}(f\times g)_*(\rho)}&
   \mr{R}(f\times g)_*\Rshom(p_1^*\mc{F},p_2^!\mc{G})\ar[u]
   }
 \end{equation*}
\end{cor}
\begin{proof}
 We have the morphisms
 \begin{equation*}
  p_{2!}(\omega_X\boxtimes\mc{G})
   :=
  p_{2!}(p_1^*\omega_X\otimes p_2^*\mc{G})
   \cong
   p_{2!}p_1^*\omega_X\otimes\mc{G}
   \cong
   q_2^*q_{1!}\omega_X\otimes\mc{G}
   \xrightarrow{q_2^*\mr{adj}\otimes\mr{id}}
   q_2^*\Lambda\otimes\mc{G}
   \cong
   \mc{G},
 \end{equation*}
 where the first isomorphism follows by the projection formula above, and the second isomorphism follows by \cite[Thm 5.5.9]{Hbook}.
 Since $\mc{G}$ is bounded below, we may take the adjoint by \cite[Thm 7.1.1]{Hbook}, and we have the morphism $\alpha\colon\omega_X\boxtimes\mc{G}\rightarrow p_2^!\mc{G}$.
 Using this morphism, we have the canonical morphism
 \begin{align*}
  \mb{D}\mc{F}\boxtimes_S\mc{G}
  \cong
  \Rshom(\mc{F},\omega_X)\boxtimes_S\Rshom(\Lambda,\mc{G})
  &\rightarrow
  \Rshom\bigl(\mc{F}\boxtimes_S\Lambda,\omega_X\boxtimes_S\mc{G}\bigr)\\
  &\cong
  \Rshom\bigl(p_1^*\mc{F},\omega_X\boxtimes_S\mc{G}\bigr)
  \xrightarrow{\alpha\circ}
  \Rshom\bigl(p_1^*\mc{F},p_2^!\mc{G}\bigr).
 \end{align*}
 Let us show the compatibility.
 Applying the commutativity of (\ref{commpushboxtime}), the following diagram commutes:
 \begin{equation*}
  \xymatrix{
   \mr{R}f_*\mb{D}(\mc{F})\boxtimes\mr{R}g_*\mc{G}\ar[d]\ar[r]&
   \Rshom\bigl(\mr{R}f_*\mc{F}\boxtimes\mr{R}g_*\Lambda_Y,\mr{R}(f\times g)_*(\omega_X\boxtimes\mc{G})\bigr)\\
  \mr{R}(f\times g)_*\bigl(\mb{D}(\mc{F})\boxtimes\mc{G}\bigr)\ar[r]&
   \mr{R}(f\times g)_*\Rshom(\mc{F}\boxtimes\Lambda,\omega_X\boxtimes\mc{G}).
   \ar[u]
   }
 \end{equation*}
 We have the adjunction morphism $\Lambda_{Y'}\rightarrow\mr{R}g_*\Lambda_Y$, which yields the morphism
 \begin{equation*}
  p_1^*\mr{R}f_*\mc{F}\cong
  \mr{R}f_*\mc{F}\boxtimes\Lambda_{Y'}
   \rightarrow
   \mr{R}f_*\mc{F}\boxtimes\mr{R}g_*\Lambda_Y.
 \end{equation*}
 On the other hand, let $q_2\colon X\times Y\rightarrow Y$ be the second projection.
 The projection formula induces the morphism $\omega_X\boxtimes\mc{G}\rightarrow q_2^!\mc{G}$.
 \begin{align*}
  \mr{R}(f\times g)_*(\omega_X\boxtimes\mc{G})&\cong
  \mr{R}(f\times\mr{id})_*\mr{R}(\mr{id}\times g)_*(\omega_X\boxtimes\mc{G})
   \rightarrow
   \mr{R}(f\times\mr{id})_*\mr{R}(\mr{id}\times g)_*q_2^!\mc{G}\\
   &\cong
   \mr{R}(f\times\mr{id})_*p'^!_2\mr{R}g_*\mc{G}
  \xleftarrow{\sim}
  \mr{R}(f\times\mr{id})_!p'^!_2\mr{R}g_*\mc{G}
  \rightarrow
  p_2^!\mr{R}g_*\mc{G},
 \end{align*}
 where $p'_2\colon X\times Y'\rightarrow Y'$ is the second projection.
 \begin{equation*}
  \Rshom\bigl(\mr{R}f_*\mc{F}\boxtimes\mr{R}g_*\Lambda_Y,\mr{R}(f\times g)_*(\omega_X\boxtimes\mc{G})\bigr)
   \rightarrow
  \Rshom\bigl(p_1^*\mr{R}f_*\mc{F},p_2^!\mr{R}g_*\mc{G}\bigr).
 \end{equation*}
 Combining this with the commutative diagram above, we get the commutative diagram in the statement.
\end{proof}

\begin{lem}
 \label{shomadj}
 Let $j\colon U\hookrightarrow X$ be an open immersion of adic spaces.
 For $\mc{F}\in D(U)$, $\mc{G}\in D(X)$, we have the canonical isomorphism
 \begin{equation*}
  \Rshom(j_!\mc{F},\mc{G})\xrightarrow{\sim}\mr{R}j_*\Rshom(\mc{F},j^*\mc{G}).
 \end{equation*}
\end{lem}
\begin{proof}
 This is a standard fact, so we only sketch.
 We have $j^*\shom(-,-)\cong\shom(j^*-,j^*-)$ by the construction of $\shom$, the functors $j^*$ and $\Rshom$ commute each other.
 Thus, we have $j^*\Rshom(j_!\mc{F},\mc{G})\cong\Rshom(\mc{F},j^*\mc{G})$, and we get the morphism by taking the adjunction.
 To check the isomorphism, it suffices to show that the morphism becomes an isomorphism after taking $\mr{R}\Gamma(V,-)$ for any affinoid open adic subspace $V$ of $X$.
 This follows by the adjointness of the pair $(j_!,j^*)$.
\end{proof}

\section{Categorical traces for rigid spaces}
\label{sec2}
In the following, we let $k$ be an nonarchimedean complete field of {\em characteristic $0$}.
Unfortunately, the framework of Bhatt-Hansen on the Zariski-constructible complexes does not seem to hold in the positive characteristic situation,
and we do not think the results of this section and the sections that follow can be generalized to arbitrary characteristic in the present form.

\subsection{}
\label{basicpropzc}
Let $\Rig_k$ be the category of taut separated finite dimensional rigid space over $k$.
We sometimes denote simply by $\Rig$ if it is clear.
By \cite[5.1.3 vi)]{Hbook}, any morphism in $\Rig_k$ is taut, and by \cite[5.1.4]{Hbook}, it admits fiber product.
For any morphism $f$ in $\Rig_k$, the extraordinary pushforward $f_!$ and extraordinary pullback $f^!$ are defined as we recalled in \ref{shripulpush}.

We freely use the formalism of Zariski-constructible sheaves developed by Bhatt and Hansen \cite{BH}.
By \cite[\S3.5]{BH}, for a morphism $f$ in $\Rig_k$, the functors $f^*$, $\mb{D}_X$, $\boxtimes_S$ preserve Zariski-constructible complexes.

\begin{lem*}
 \label{basicpropzc}
 Let $f\colon X\rightarrow Y$ be a morphism in $\Rig_k$, and let $\mc{F},\mc{G}\in D^{\mr{b}}(Y)$.
 \begin{enumerate}
  \item\label{basicpropzc-1}
       There is a canonical isomorphism $\Rshom(f^*\mc{F},f^!\mc{G})\cong f^!\Rshom(\mc{F},\mc{G})$.

  \item If $\mc{F}$, $\mc{G}$ are Zariski-constructible, there is a canonical isomorphism $f^*\mb{D}(\mc{F})\cong\mb{D}f^!(\mc{F})$.

  \item\label{basicpropzc-3}
       If $\mc{F}$ belongs to $D^{\mr{b}}_{\mr{zc}}(Y)$, so is $f^!\mc{F}$.
       More precisely, the cohomological amplitude is in $[-2\dim(X),2\dim(Y)]$.
 \end{enumerate}
\end{lem*}
\begin{proof}
 For the first claim, let us construct the morphism.
 We have the morphism
 \begin{equation*}
  f_!\Rshom(f^*\mc{F},f^!\mc{G})\otimes\mc{F}
   \cong
   f_!\bigl(\Rshom(f^*\mc{F},f^!\mc{G})\otimes f^*\mc{F}\bigr)
   \xrightarrow{\mr{ev}}
   f_!f^!\mc{G}\xrightarrow{\mr{adj}}\mc{G},
 \end{equation*}
 where $\mr{ev}$ is the evaluation morphism, and $\mr{adj}$ is the adjunction morphism.
 By taking the adjoint, we get the morphism, which we call $\alpha$, of the claim.
 To show that this is an isomorphism, by Yoneda's lemma, it suffices to show that $\mr{Hom}_{D(X)}(\mc{H},\alpha)$ is an isomorphism of any $\mc{H}\in D^\mr{b}(X)$.
 This can be checked easily using the projection formula, and leave the details to the reader.

 Let us show the second claim.
 Let us construct the morphism $f^*\mb{D}_Y(\mc{F})\rightarrow\mb{D}_Xf^!(\mc{F})$.
 We have the morphism
 \begin{equation*}
  f^!\mc{F}\otimes_Xf^*\mb{D}_Y\mc{F}\rightarrow f^!(\mc{F}\otimes_Y\mb{D}_Y\mc{F})\rightarrow f^!\omega_Y\cong\omega_X,
 \end{equation*}
 where the first morphism is the adjunction of the morphism $f_!(f^!\mc{F}\otimes f^*\mb{D}_Y\mc{F})\cong f_!f^!\mc{F}\otimes\mb{D}_Y\mc{F}\rightarrow\mc{F}\otimes\mb{D}_Y\mc{F}$
 given by the projection formula.
 We must show that the morphism is an isomorphism.
 Since the verification is local, we may assume that $X$, $Y$ are affinoid.
 By taking the factorization $X\rightarrow\mb{D}^n_Y\rightarrow Y$ for some $n$, it suffices to show the claim for a smooth morphism and a closed immersion separately.
 For a smooth morphism, this follows by the Poincar\'{e} duality \cite[7.5.3]{Hbook}.
 For a closed immersion, this follows by \cite[Thm 3.21 (4)]{BH}.

 By \ref{basicpropzc-1} together with the biduality \cite[Thm 3.21]{BH} imply that there is an isomorphism $f^!(\mc{F})\cong \mb{D}_Y\circ f^*\circ\mb{D}_X(\mc{F})$.
 Now, the final boundedness follows by \cite[Lem 3.30]{BH}.
\end{proof}

\subsection{}
Let $S\in\Rig_k$.
Let us define the 2-category of cohomological correspondences $\Coh\Rig_S$ as in \cite{LZ}.
The objects consist of pairs $(X,\mc{F})$ such that $X\in\Rig_{/S}$ and $\mc{F}\in D(X,\Lambda)$.
A morphism $(X,\mc{F})\rightarrow(Y,\mc{G})$ is a pair $(c,u)$ where $c$ is a correspondence $X\xleftarrow{p} C\xrightarrow{q} Y$ in $\Rig_{/S}$
and a morphism $u\colon p^*\mc{F}\rightarrow q^!\mc{G}$ called the ($c$-){\em cohomological correspondence}.
If we are given morphisms $X\leftarrow C\rightarrow Y$ and $X\leftarrow C'\rightarrow Y$,
a 2-morphism is a {\em proper} morphism $C\rightarrow C'$ making the evident diagram commutative,
and some condition on the morphisms of complexes as in \cite[Construction 2.6]{LZ}.

As in the scheme case, $\Coh\Rig_S$ admits internal mapping objects.
More precisely, we have
\begin{equation*}
 \shom\bigl((X,\mc{F}),(Y,\mc{G}))\bigr)
  \cong
  \bigl(X\times_S Y,\Rshom(p_X^*\mc{F},p_Y^!\mc{G})\bigr),
\end{equation*}
where $p_-$ is the projection.
The verification is similar to \cite[Lem 2.8]{LZ}, and we leave the verification to the reader.

\subsection{}
\label{dualobjpoin}
For a rigid space $X$, we denote by $D_{\mr{zctf}}(X)$ the subcategory of $D_{\mr{zc}}$ spanned by complexes {\em locally} of finite tor-amplitude.
Note that an object of $D_{\mr{zctf}}(X)$ may {\em not} be bounded when $X$ is not quasi-compact.

\begin{thm*}
 An object $(X,\mc{F})\in\Coh\Rig_k:=\Coh\Rig_{\mr{Spa}(k)}$ such that $\mc{F}\in D_{\mr{zctf}}(X)$ is dualisable.
 The dual of $\mc{F}$ is $\mb{D}_X(\mc{F})$.
\end{thm*}

This theorem will be proved in \ref{pfdual}.
Let $f\colon T\rightarrow S$ be a morphism of rigid spaces.
Since $\Rig$ admits fiber products, there is the pullback functor $\Rig_{/S}\rightarrow\Rig_{/T}$ sending $X\rightarrow S$ to $X_T:=X\times_ST\rightarrow T$.
This induces the 2-functor $\Coh\Rig_S\rightarrow\Coh\Rig_T$ in a similar way as the proof of \cite[Prop 2.26]{LZ}.
Informally, this functor sends $(X,\mc{F})$ to $(X_T,f_X^*\mc{F})$, where $f_X\colon X_T\rightarrow X$,
and the cohomological correspondence $u\colon p^*\mc{F}\rightarrow q^!\mc{G}$ as above is sent to
\begin{equation*}
 p_T^*\mc{F}_T\cong f_C^*p^*\mc{F}\xrightarrow{f_C^*u}f_C^*q^!\mc{G}\rightarrow q_T^!\mc{G}_T.
\end{equation*}
Since pullback commutes with tensor product of sheaves, this 2-functor is monoidal.
This implies that pullback of dualisable object is dualisable.

\begin{lem}
 \label{shrbox}
 Let $f\colon X\rightarrow X'$ in $\Rig$, and $Y\in\Rig$.
 For $\mc{F}\in D^{(\mr{b})}_{\mr{zc}}(X')$ and $\mc{G}\in D_{\mr{zctf}}(Y)$,
 the canonical morphism $f^!\mc{F}\boxtimes\mc{G}\rightarrow(f\times\mr{id})^!(\mc{F}\boxtimes\mc{G})$ is an isomorphism.
\end{lem}
\begin{proof}
 Let us construct the morphism first.
 Let $p_{X^{(\prime)}}\colon X^{(\prime)}\times Y\rightarrow X^{(\prime)}$ and $p_Y\colon X'\times Y\rightarrow Y$ be projections.
 In view of the boundedness Lemma \ref{basicpropzc}.\ref{basicpropzc-3}, $f^!\mc{F}$ is locally bounded as well.
 We have
 \begin{equation*}
  (f\times\mr{id})_!(f^!\mc{F}\boxtimes\mc{G})\cong
  (f\times\mr{id})_!\bigl(p_X^*f^!\mc{F}\otimes(f\times\mr{id})^*p_Y^*\mc{G}\bigr)
  \cong
  p_{X'}^*f_!f^!\mc{F}\otimes p_Y^*\mc{G}
  \rightarrow
  p_{X'}\mc{F}\otimes p_Y^*\mc{G},
 \end{equation*}
 where the second isomorphism follows by \cite[Thm 5.5.9]{Hbook} thanks to the boundedness of $f^!\mc{F}$.
 Taking the adjoint, we get the morphism in the lemma.

 Now, the verification is local, and in particular, we may assume that $X$, $X'$ are affinoid.
 We may factor $f$ as $X\rightarrow\mb{D}_{X'}^n\rightarrow X'$ where the first morphism is a closed immersion and the second is the projection.
 If $f$ is smooth, the claim follows by the Poincar\'{e} duality \cite[Thm 7.5.3]{Hbook}, so it suffices to show the isomorphism in the case where $f$ is a closed immersion.
 Since $X'$ is quasi-compact, $\mc{F}$ is bounded.
 Thus, we may assume that $\mc{F}$ is a $\Lambda$-module.
 We may take a finite filtration $\mc{F}_{\bullet}$ on $\mc{F}$ such that $\mr{gr}_i(\mc{F}_{\bullet})$ is a $\Lambda/\ell$-module.
 By replacing $\mc{F}$ by $\mr{gr}_i(\mc{F})$, we may assume that $\mc{F}$ is a $\Lambda/\ell$-module.
 Since $\mc{G}$ is assumed to be of finite Tor-dimension, $\mc{G}\otimes^{\mr{L}}_{\Lambda}(\Lambda/\ell)$ remains bounded, and we may assume that $\Lambda=\mb{Z}/\ell$.
 By \cite[Prop 3.6]{BH}, we may assume that $\mc{F}$ and $\mc{G}$ are constant sheaves $M_{X'}$, $N_Y$ for some finite $\Lambda$-modules $M$, $N$.
 Since $N$ is a (bounded) complex of $\mb{F}_\ell$-vector spaces, we may assume that $N=\Lambda$.
 Namely, we are reduced to showing that the morphism
 \begin{equation}
  \label{coreisomclose}
  \tag{$\star$}
  \mr{pr}^*f^!M_{X'}\rightarrow(f\times\mr{id})^!M_{X'\times Y}
 \end{equation}
 is an isomorphism where $\mr{pr}^{(\prime)}:=p_{X^{(\prime)}}$ is the projection.
 Let $j\colon U:=(X'\setminus X)\hookrightarrow X'$ be the open immersion.
 By localization sequence, this is equivalent to showing that the morphism
 \begin{equation}
  \label{coreisomopen}
  \tag{$\star\star$}
   \mr{pr}'^*\mr{R}j_*M_{U}\rightarrow\mr{R}(j\times\mr{id})_*M_{U\times Y}
 \end{equation}
 is an isomorphism.

 We wish to show (\ref{coreisomopen}).
 By resolution of singularities \cite[Thm 1.1.13]{T}, we can find proper hypercovers $\epsilon_{\bullet}\colon X'_{\bullet}\rightarrow X'$
 and $\delta_{\bullet}\colon Y_{\bullet}\rightarrow Y$ such that the following holds:
 \begin{itemize}
  \item $X'_i$, $Y_i$ are smooth rigid spaces over $k$;

  \item $X'_i\times_{X'}X$ is a simple normal crossing divisor in $X'_i$.
 \end{itemize}
 Since proper surjective morphism of rigid spaces is stable under pullbacks, $X'\times Y_{\bullet}\rightarrow X'\times Y$ is a proper hypercover as well.
 By the proper base change theorem of rigid spaces, the cohomological descent is effective.
 In particular, we have $M_{X'}\cong\mr{R}\invlim_{\bf{\Delta}}\mr{R}\delta_{\bullet*}M_{X'_{\bullet}}$,
 $M_{X'\times Y}\cong\mr{R}\invlim_{\bf{\Delta}}\mr{R}(\mr{id}\times\delta_{\bullet})_*M_{X'\times Y_{\bullet}}$.
 Since $\mr{R}(j\times\mr{id})_*$ is a right adjoint, it commutes with arbitrary limits.
 Thus, we have
 \begin{align*}
  \mr{R}(j\times\mr{id})_*M_{U\times Y}
   &\cong
   \mr{R}(j\times\mr{id})_*\mr{R}\invlim\mr{R}(\mr{id}\times\delta_{\bullet})_*M_{U\times Y_{\bullet}}
   \cong
   \mr{R}\invlim\mr{R}(j\times\mr{id})_*\mr{R}(\mr{id}\times\delta_{\bullet})_*M_{U\times Y_{\bullet}}\\
  &\cong
  \mr{R}\invlim\mr{R}(\mr{id}\times\delta_{\bullet})_*\mr{R}(j\times\mr{id})_*M_{U\times Y_{\bullet}}
 \end{align*}
 On the other hand, we have
 \begin{align*}
  \mr{pr}'^*\mr{R}j_*M_U
  \cong
  \mr{R}\invlim\mr{R}(\mr{id}\times\delta_{\bullet})_*(\mr{id}\times\delta_{\bullet})^*\mr{pr}'^*\mr{R}j_*M_U
  \cong
  \mr{R}\invlim\mr{R}(\mr{id}\times\delta_{\bullet})_*\mr{pr}'^*_{\bullet}\mr{R}j_*M_U,
 \end{align*}
 where $\mr{pr}'_{\bullet}:=\mr{pr}'\circ(\mr{id}\times\delta_{\bullet})$.
 Since these two isomorphisms are compatible with the morphism (\ref{coreisomopen}), it suffices to show that (\ref{coreisomopen}) is an isomorphism for $Y_{\bullet}$.
 In particular, we may assume that $Y$ is smooth.

 Similarly, we have
 \begin{equation*}
  \mr{R}(j\times\mr{id})_*M_{U\times Y}
   \cong
   \mr{R}\invlim\mr{R}(\epsilon_{\bullet}\times\mr{id})_*\mr{R}(j_{\bullet}\times\mr{id})_*M_{U_{\bullet}\times Y},
 \end{equation*}
 where $j_{\bullet}\colon U_{\bullet}:=X\times_{X'}X'_{\bullet}\hookrightarrow X'_{\bullet}$ is the base change.
 Now, let $a\colon A\rightarrow B$ be a morphism of topoi, and let $\mc{F}_{\bullet}\colon\mbf{\Delta}\rightarrow\mc{D}^{\geq0}(B)$
 be a functor of $\infty$-categories, in other words a cosimplicial object.
 Then $a^*\mr{R}\invlim(F_{\bullet})\cong\mr{R}\invlim(a^*F_{\bullet})$.
 Indeed, we have the spectral sequence $E_1^{p,q}=\mr{H}^qF_p\Rightarrow\mr{R}^{p+q}\invlim(F_{\bullet})$.
 The construction of this spectral sequence is compatible with pullback, and since $a^*$ is exact, the claim is proved.
 Using this, we have
 \begin{align*}
  \mr{pr}'^*\mr{R}j_*M_U
  \cong
  \mr{pr}'^*\mr{R}\invlim\mr{R}\epsilon_{\bullet*}\mr{R}j_{\bullet*}M_{U_{\bullet}}
  &\cong
  \mr{R}\invlim\mr{pr}'^*\mr{R}\epsilon_{\bullet*}\mr{R}j_{\bullet*}M_{U_{\bullet}}\\
  &\cong
  \mr{R}\invlim\mr{R}(\epsilon_{\bullet}\times\mr{id})_*\mr{pr}'_{\bullet}\mr{R}j_{\bullet*}M_{U_{\bullet}},
 \end{align*}
 where the first isomorphism follows by the same argument as above, and the last isomorphism follows by proper base change theorem.
 By these two displayed isomorphisms, we are reduced to showing (\ref{coreisomopen}) in the case where $X$ is smooth and $X'$ is a simple normal crossing divisor.
 This is equivalent to showing (\ref{coreisomclose}) in the same situation.
 By using the induction on the number of irreducible components of $X$, which is finite by the quasi-compactness of $X$, and the Mayer-Vietoris sequence,
 we may further assume that $X$ is smooth.
 Then the morphism is an isomorphism by using \cite[Thm 7.5.3]{Hbook}.
\end{proof}

\begin{cor}
 \label{dualityisom}
 Let $X,Y\in\Rig_k$, and let $\mc{F}\in D^{(\mr{b})}_{\mr{zc}}(X)$, $\mc{G}\in D_{\mr{zctf}}(Y)$.
 Then the canonical morphism $\mb{D}(\mc{F})\boxtimes\mc{G}\rightarrow\Rshom(p_X^*\mc{F},p_Y^!\mc{G})$ of
 Corollary {\normalfont\ref{dualhompushcomp}} is an isomorphism in $D(X\times Y)$.
 Here, $p_-$ is a projection from $X\times Y$ to $-$.
\end{cor}
\begin{proof}
 The verification is local, and we may assume $X$, $Y$ to be affinoid.
 By \cite[Prop 3.6]{BH}, we may assume that $\mc{F}$ is a constant sheaf $M_X$, where $M$ a finitely generated $\Lambda$-module.
 Let $i$ be an integer.
 Since $\mc{G}$ is bounded below, there exists $N\gg0$ such that, for any $\mc{K}\in D^{\leq-N}(X)$,
 $\mr{R}^i\shom(p_X^*\mc{K},p_Y^!\mc{G})=0$.
 On the other hand, the finiteness of tor-amplitude of $\mc{G}$ guaranties that there exists $N\gg0$ such that, for any $\mc{K}\in D^{\leq-N}(X)$,
 $\mc{H}^i\bigl(\mb{D}(\mc{K})\boxtimes\mc{G}\bigr)=0$.
 Since $\Lambda$ is noetherian, we can take a resolution of $M$ by finite free $\Lambda$-modules, and thus we may assume that $M=\Lambda$.
 This case is equivalent to showing that the morphism $\omega_X\boxtimes\mc{G}\rightarrow p_Y^!\mc{G}$ is an isomorphism.
 This is a particular case of Lemma \ref{shrbox} when $f$ is the structural morphism of $X$ and $\mc{F}$ is the constant sheaf.
\end{proof}

\subsection{Proof of Theorem \ref{dualobjpoin}}\mbox{}\label{pfdual}\\
Let us complete the proof of the theorem.
Let $p_i\colon X\times X\rightarrow X$ be the $i$-th projection.
In view of \cite[Lem 1.4]{LZ}, we must show that the canonical morphism $\mb{D}_X(\mc{F})\boxtimes\mc{F}\rightarrow\Rshom(p_1^*\mc{F},p_2^!\mc{F})$ is a split epimorphism.
The previous corollary states that this morphism is an isomorphism.
\qed

\subsection{}
\label{Lefnot}
Theorem \ref{dualobjpoin} allows us to consider the categorical trace for an $(X,\mc{F})$ in $\Coh\Rig_k$ and its endomorphism.
Let us give an explicit description of it.
Let $X$ be a rigid space over $k$.
Assume we are given a correspondence $X\xleftarrow{q_1}W\xrightarrow{q_2}Y$ and a cohomological correspondence $\alpha\colon q_1^*\mc{F}\rightarrow q_2^!\mc{G}$.
Let $\gamma:=(q_1,q_2)\colon W\rightarrow X\times Y$, and assume $\mc{F}\in D^{\mr{b}}_{\mr{zc}}(X)$, $\mc{G}\in D_{\mr{zctf}}(Y)$.
We have the sequence of morphisms
\begin{align*}
 \mr{R}\mr{Hom}(q_1^*\mc{F},q_2^!\mc{G})
  &\cong
  \mr{R}\Gamma\bigl(W,\Rshom(q_1^*\mc{F},q_2^!\mc{G})\bigr)
  \cong
  \mr{R}\Gamma\bigl(W,\gamma^!\Rshom(p_1^*\mc{F},p_2^!\mc{G})\bigr)\\
  &\xleftarrow{\sim}
 \mr{R}\Gamma\bigl(W,\gamma^!(\mb{D}\mc{F}\boxtimes\mc{G})\bigr),
\end{align*}
where we used Lemma \ref{basicpropzc}.\ref{basicpropzc-1} for the second isomorphism.
Now, let us consider the case where $X=Y$ and $\mc{F}=\mc{G}$.
Let $F:=\mr{Fix}(\gamma):=W\times_{X\times X,\Delta}X$, and $\gamma'\colon F\rightarrow X$ the base change of $\gamma$ by $\Delta$.
In this case, we have
\begin{equation*}
 \mr{R}\mr{Hom}(q_1^*\mc{F},q_2^!\mc{F})\cong\mr{R}\Gamma\bigl(W,\gamma^!(\mb{D}\mc{F}\boxtimes\mc{F})\bigr)
  \xrightarrow{\Delta^*}
  \mr{R}\Gamma\bigl(F,\gamma'(\mb{D}\mc{F}\otimes\mc{F})\bigr)
  \xrightarrow{\mr{ev}}
  \mr{R}\Gamma(F,\gamma'^!\omega_X)
  \cong
  \mr{R}\Gamma(F,\omega_F).
\end{equation*}
Let $C$ be a connected component of $F$.
Then we have the projection morphism $\mr{R}\Gamma(F,\omega_F)\rightarrow\mr{R}\Gamma(C,\omega_F)$.
Composing all of these, we have the morphism
\begin{equation*}
 \mr{Tr}_C\colon
  \mr{R}\mr{Hom}(q_1^*\mc{F},q_2^!\mc{F})
  \rightarrow
  \mr{R}\Gamma(C,\omega_F).
\end{equation*}
Furthermore, assume $C$ is {\em proper}.
We have the adjunction map $\mr{adj}\colon\mr{R}\Gamma(C,\omega_F)\xleftarrow{\sim}\pi_{C!}\pi_C^!\xrightarrow{\mr{adj}}\Lambda$
where $\pi_C$ is the structural morphism.
We define $\mr{Lef}_C:=\mr{adj}\circ\mr{Tr}_C$.
The value of $\mr{Lef}_C$ at $\alpha\in\mr{Hom}(q_1^*\mc{F},q_2^!\mc{G})$ is called the {\em local Lefschetz number} of $\alpha$.
We often write $\mr{Lef}$ for $\mr{Lef}_F$.

\section{Generalization of Mieda's formula}
\label{sec3}
In this section, we generalize Mieda's open Lefschetz formula \cite{M}.
Throughout this section, we assume that the base field $k$ is algebraically closed (of characteristic $0$).

\subsection{}
First, we need to check that the cohomology is finite dimensional in order for the trace to make sense.

\begin{lem*}
 Let $X$ be a quasi-compact quasi-separated {\normalfont(}resp.\ and taut{\normalfont)} rigid space over $k$
 and $\mc{F}\in D^{\mr{b}}_{\mr{zc}}(X)$.
 Then $\mr{R}\Gamma(X,\mc{F})$ {\normalfont(}resp.\ $\mr{R}\Gamma_{\mr{c}}(X,\mc{F})${\normalfont)} belongs to $D^{\mr{b}}_{\mr{fin}}(\Lambda)$.
 Furthermore, if $\mc{F}$ moreover has finite tor-amplitude, so is $\mr{R}\Gamma_{\mr{c}}(X,\mc{F})$.
 In other words, $\mr{R}\Gamma_{\mr{c}}(X,\mc{F})$ is a perfect $\Lambda$-complex.
\end{lem*}
\begin{proof}
 Since $X$ is of finite dimension, the boundedness follows by \cite[Cor 2.8.3]{Hbook}, \cite[Prop 5.5.1]{Hbook}.
 Let us show the finiteness.
 In view of \cite[Prop 3.6]{BH}, we may assume that $\mc{F}$ is a constant $\Lambda$-module.
 In this case, $\mc{F}$ is constructible in the sense of \cite[Def 2.7.2]{Hbook}.
 Thus, we may apply the finiteness theorem of Huber \cite[Prop 6.1.1, Prop 6.2.1]{Hbook}.
 Finally, assume $\mc{F}$ has tor-amplitude $[a,b]$.
 Let $M$ be a finitely generated $\Lambda$-module.
 Then by the projection formula, we have $\mr{R}\Gamma_{\mr{c}}(X,\mc{F})\otimes^{\mr{L}}M\cong\mr{R}\Gamma_{\mr{c}}\bigl(X,\mc{F}\otimes^{\mr{L}}M\bigr)$.
 Since $\mc{F}\otimes^{\mr{L}}M\in D^{[a,b]}(X)$, we have $\mr{R}\Gamma_{\mr{c}}\bigl(X,\mc{F}\otimes^{\mr{L}}M\bigr)\in D^{[a,b+2\dim(X)]}(\Lambda)$
 by \cite[Prop 5.5.8]{Hbook},
 and the thus $\mr{R}\Gamma_{\mr{c}}(X,\mc{F})$ has tor-amplitude $[a,b+2\dim(X)]$.
\end{proof}

\begin{rem*}
 Let $X$ be the same as in the lemma, and take $\mc{G}\in D_{\mr{tf}}(X)$.
 In fact, $\mr{R}\Gamma(X,\mc{G})$ has finite tor-amplitude as well.
 Indeed, in the same way, we only need to show that the canonical homomorphism
 $\mr{R}\Gamma(X,\mc{G})\otimes^{\mr{L}}M\rightarrow\mr{R}\Gamma(X,\mc{G}\otimes^{\mr{L}}M)$ is an isomorphism.
 This in fact holds for $\mc{G}\in D(X)$, $M\in D(\Lambda)$.
 Indeed, Lemma \ref{commfillim} implies that we may assume $M=\Lambda$, and in this case, the claim is immediate.
\end{rem*}

\subsection{}
\label{coractcoh}
Let $X\xleftarrow{q_1}W\xrightarrow{q_2} Y$ be a correspondence in $\Rig_k$.
Assume further that {\em $q_1$ is proper},
and $\alpha\colon q_1^*\mc{F}\rightarrow q_2^!\mc{G}$ be a cohomological correspondence.
Then we have the endomorphism
\begin{equation*}
 \alpha_*\colon
  \mr{R}\Gamma_{\mr{c}}(X,\mc{F})
   \rightarrow
   \mr{R}\Gamma_{\mr{c}}(W,q_1^*\mc{F})
   \xrightarrow{\alpha}
   \mr{R}\Gamma_{\mr{c}}(W,q_2^!\mc{G})
   \cong
   \mr{R}\Gamma_{\mr{c}}(Y,q_{2!}q_2^!\mc{G})
   \rightarrow
   \mr{R}\Gamma_{\mr{c}}(Y,\mc{G}).
\end{equation*}
When $X$ is quasi-compact, $\mc{F}=\mc{G}$, and $\mc{F}$ belongs to $D_{\mr{zctf}}(X)$,
the trace $\mr{tr}(\alpha_*)\in\Lambda$ is well-defined thanks to the previous lemma.

\subsection{}
\label{Miedacond}
Let $X$ be a rigid space over $k$, and let $w\colon X\leftarrow W\rightarrow X$ be a correspondence in $\Rig$.
We have the universal compactification $X\hookrightarrow X^{\mr{c}}$ as an adic space.
By the universal property of the compactification, the correspondence extends to
$f^{\mr{c}}\colon X^{\mr{c}}\xleftarrow{w^{\mr{c}}_1}W^{\mr{c}}\xrightarrow{w^{\mr{c}}_2}X^{\mr{c}}$.
The couple $(X,w)$ is said to satisfy the {\em Mieda condition} if the following condition holds:
\begin{quote}
 For any point $x\in W^{\mr{c}}\setminus W$ (of the adic space), we have $w^{\mr{c}}_1(x)\neq w^{\mr{c}}_2(x)$.
\end{quote}

\begin{lem*}
 The couple $(X,w)$ satisfies Mieda condition if and only if there {\em exists} compactifications as pseudo-adic spaces
 $X\hookrightarrow\overline{X}$ and $\overline{w}\colon\overline{W}\rightarrow\overline{X}\times\overline{X}$ of $(X,w)$ in the sense of {\normalfont\cite[Def 5.1.8]{Hbook}}
 such that for any $x\in\overline{W}\setminus W$, we have $\overline{w}_1(x)\neq\overline{w}_2(x)$, where $\overline{w}_i:=\mr{pr}_i\circ\overline{w}$.
\end{lem*}
\begin{proof}
 Let $X\rightarrow S$ be a morphism of analytic adic spaces which is locally of $+$-weakly finite type, separated and taut.
 We have the universal compactification $X^{\mr{c}}$ thanks to \cite[Thm 5.1.5]{Hbook}.
 Let $X\rightarrow Y$ be a morphism of pseudo-adic spaces over $S$ such that $Y$ is proper.
 We claim that there exists a unique morphism $X^{\mr{c}}\rightarrow Y$ over $S$ having the evident compatibilities.
 Indeed, we have the morphism $a\colon X\rightarrow\ul{Y}$ of adic spaces.
 Let $X\hookrightarrow Z\xrightarrow{b}\ul{Y}$ be the universal compactification of $a$.
 We have $b^{-1}(|Y|)=Z$, because $b^{-1}(|Y|)$ is a closed subset of $Z$ which contains $X$ and $X$ is dense in $Z$ by \cite[Thm 5.1.5]{Hbook}.
 Thus, we have the morphism of pseudo-adic spaces $X\rightarrow Z\xrightarrow{b'}Y$ over $S$.
 Since $b'$ is proper and $Y$ is proper over $S$ by assumption, $Z$ is proper over $S$.
 Thus, we have a morphism $X^{\mr{c}}\rightarrow Z$, which yields the morphism $X^{\mr{c}}\rightarrow Y$.
 Since $Y$ is separated over $S$, the uniqueness of the morphism follows, and the claim follows.

 Now, by the universality we proved, we have the morphisms $X^{\mr{c}}\rightarrow\overline{X}$ and $g\colon W^{\mr{c}}\rightarrow\overline{W}$
 compatible with the inclusion and the extensions of the correspondence.
 If $z\in W^{\mr{c}}\setminus W$ is a fixed point, $g(z)$ is a fixed point of $\overline{w}$ as well.
\end{proof}

\begin{thm}
 \label{singMie}
 Let $X$ be a quasi-compact separated rigid space, and let $w\colon W\rightarrow X\times X$ be a correspondence in $\Rig$
 such that its composite with the first projection is proper.
 Assume that $(X,w)$ satisfies the Mieda condition.
 Let $\mc{F}\in D_{\mr{zctf}}(X)$, and assume we are given a cohomological correspondence $\alpha$ with respect to $w$.
 Then we have
 \begin{equation*}
  \mr{tr}\bigl(\alpha_*\colon\mr{R}\Gamma_{\mr{c}}(X,\mc{F})\bigr)=\mr{Lef}(\alpha).
 \end{equation*}
\end{thm}

\begin{rem*}
\begin{enumerate}
 \item Let $f\colon X\rightarrow X$ be an endomorphism.
       Then we have the correspondence $X\xleftarrow{\mr{id}}X\xrightarrow{f}X$.
       We have the trivial cohomological correspondence $\mr{id}^*\omega_X\cong\omega_X\cong f^!\omega_X$, and we have the associated action on the cohomology
       $\mr{R}\Gamma_{\mr{c}}(X,\omega_X)\rightarrow\mr{R}\Gamma_{\mr{c}}(X,\omega_X)$.
       Via Poincar\'{e} duality, this morphism can be identified with the dual of the pullback morphism $f^*\colon\mr{R}\Gamma(X,\Lambda)\rightarrow\mr{R}\Gamma(X,\Lambda)$.

 \item Let $\overline{\gamma}\colon\overline{W}\rightarrow\overline{X}\times\overline{X}$ be a compactification (as adic spaces) of $\gamma$.
       Let $j\colon X\hookrightarrow\overline{X}$ be the open immersion.
       If $q_1\colon W\rightarrow X$ is proper, the cohomological correspondence $\alpha$
       extends as a cohomological correspondence $\overline{\alpha}\colon q_1^*j_!\mc{F}\rightarrow q_2^!j_!\mc{F}$.

 \item As pointed out by Mieda in \cite[Rem 3.14]{M}, $W\times_{X\times X,\Delta}X$ is proper over $k$ if the Mieda condition is satisfied.
       This makes it possible to consider the homomorphism $\alpha_*$ in the statement of the theorem.
\end{enumerate}
\end{rem*}

We may prove the theorem by generalizing suitably the corresponding results of \cite{M}, and it will be given in \ref{proofofLFT}.
From now on till the end of this section, we assume
\begin{quote}
 all adic spaces are assumed to be locally of $+$-weakly finite type, taut, separated over the algebraically closed field $k$.
\end{quote}

\begin{lem}
 \label{Miedakunn}
 Let $j'\colon U\hookrightarrow Y$ be a open immersion of quasi-compact adic spaces, and assume $U$ to be a rigid space.
 Let $X$ be a quasi-compact adic space, and let $\mc{F}\in D(X)$, $\mc{G}\in D^{\mr{b}}_{\mr{zctf}}(U)$.
 Then the K\"{u}nneth homomorphism $\kappa\colon\mr{R}\Gamma(X,\mc{F})\otimes^{\mr{L}}\mr{R}\Gamma(Y,j'_!\mc{G})\rightarrow\mr{R}\Gamma(X\times_SY,\mc{F}\boxtimes j'_!\mc{G})$
 is an isomorphism.
\end{lem}
\begin{proof}
 This is a generalization of \cite[Prop 3.6]{M}.
 Since $X$ and $Y$ are quasi-compact, $\mr{R}\Gamma$ commutes with filtered colimit in $D(X)$ and $D(X\times Y)$ by Lemma \ref{commfillim}.
 Since $D(X)$ is generated by filtered colimit and $D^{\mr{b}}(X)$, it suffices to show the isomorphism in the case $\mc{F}$ is a sheaf of $\Lambda$-modules.
 As in the proof of Lemma \ref{shrbox}, we may assume $\Lambda=\mb{Z}/\ell$.
 By \cite[Prop 3.6]{BH}, it suffices to show the lemma for $\mc{G}$ of the form $f_*\Lambda$ for some {\em finite} morphism $f\colon V\rightarrow U$.
 By the universal property of the universal compactification, we have the following commutative diagram of adic spaces
 \begin{equation*}
  \xymatrix{
   V\ar[r]^-{k}\ar[d]_{f}&\overline{V}\ar[d]^{g}\\
  U\ar[r]^-{j'}&Y.
   }
 \end{equation*}
 Since $V$ and $U$ are quasi-compact, $g$ is proper by \cite[Cor 5.1.6]{Hbook}.
 We have $j'_!f_*\Lambda_V\cong \mr{R}g_*k_!\Lambda_V$ by \cite[Thm 5.5.4]{Hbook}.
 Furthermore, since $g$ is proper, it is standard that the projection formula and the proper base change formula \cite[Thm 5.5.1, iii), iv)]{Hbook}
 provide the K\"{u}nneth isomorphism $\mc{F}\boxtimes\mr{R}g_*(k_!\Lambda_V)\cong\mr{R}(\mr{id}\times g)_*(\mc{F}\boxtimes k_!\Lambda_V)$.
 Thus, we are reduced to proving the case $\mc{G}=\Lambda_U$.
 This is exactly the content of \cite[Prop 3.6]{M}.
\end{proof}

\begin{lem}
 \label{univcoeflem}
 Let $\pi\colon X\rightarrow\mr{Spa}(k)$ be the structural morphism of a quasi-compact quasi-separated finite dimensional {\em rigid space} $X$.
 For $M\in D^\mr{b}(\Lambda)$ {\normalfont(}not a complex of sheaves{\normalfont)},
 we have the canonical isomorphism $(\mr{R}\pi_*\pi^!\Lambda)\otimes^{\mr{L}}M\xrightarrow{\sim}\mr{R}\pi_*\pi^!M$.
\end{lem}
\begin{proof}
 Let $f\colon X\rightarrow Y$ be a morphism between quasi-compact quasi-separated rigid varieties.
 Note that $f^!\Lambda$ is bounded by \cite[Rem 3.13]{BH}.
 Using the projection formula \cite[Thm 5.5.9]{Hbook}, we have the morphism
 \begin{equation*}
  f_!(f^!\Lambda\otimes^{\mr{L}}M)
   \cong
   f_!f^!\Lambda\otimes^{\mr{L}}M
   \xrightarrow{\mr{adj}_f\otimes\mr{id}}
   M.
 \end{equation*}
 By taking the adjunction, we have the morphism $f^!\Lambda\otimes M\rightarrow f^!M$.
 Let us show that this morphism is an isomorphism.
 Since the verification is local, we may assume that $X$ is affinoid.
 We may factor $f$ as $X\hookrightarrow\mb{D}^n_Y\rightarrow Y$.
 Thus, we may treat the case where $f$ is smooth and a closed immersion separately.
 The smooth case follows by \cite[Thm 7.5.3]{Hbook}.
 Let us treat the closed immersion case.
 Let $X=\mr{Spa}(A)$, and put $\mc{X}:=\mr{Spec}(A)$.
 Let $i\colon\mc{Z}\hookrightarrow\mc{X}$ be the closed immersion such that $i^{\mr{an}}=f$.
 By considering the localization exact sequence for $i$ and \cite[Prop 3.7]{BH}, $i^!$ commutes with the analytification functor.
 Let $M$ be a $\Lambda$-module (not necessarily of finite type).
 Note that $i^!$  commutes with filtered colimits.
 Indeed, by taking the filtration of $M$ by $\mb{Z}/\ell$-modules, we may assume that $\Lambda=\mb{Z}/\ell$.
 In this case, its left adjoint $i_*$ preserves constructible sheaves, which are nothing but the compact objects in the category of $\mb{Z}/\ell$-modules,
 and the commutation follows.
 Thus, we have
 \begin{equation*}
  f^!M
   \cong
  i^{\mr{an}!}M
   \cong
  (i^!M)^\mr{an}
   \cong
   (i^!\Lambda\otimes M)^{\mr{an}}
   \cong
   i^{\mr{an}!}\Lambda\otimes M
   \cong
   f^!\Lambda\otimes M.
 \end{equation*}

 To conclude the proof, we have
 \begin{equation*}
  (\mr{R}\pi_*\pi^!\Lambda)\otimes^{\mr{L}}M
   \rightarrow
   \mr{R}\pi_*\bigl(\pi^!\Lambda\otimes^{\mr{L}}M\bigr)
   \xrightarrow{\sim}
   \mr{R}\pi_*\pi^!M,
 \end{equation*}
 where the first morphism is the canonical morphism and the second by what we have proved above.
 It suffices to show that the first morphism is an isomorphism.
 However, the morphism commutes with the filtered colimit on $M$ by Lemma \ref{commfillim}.
 Thus, it suffices to check that the morphism is an isomorphism in the case where $M=\Lambda$, in which case the claim is evident.
\end{proof}

\subsection{}
\label{dualgl}
In the presence of ``adic boundary'', Corollary \ref{dualityisom} no longer holds already in the constant sheaf case.
An important observation of Mieda is that, surprisingly, if we take the global section, it becomes an isomorphism.
We have the following non-constant version of this observation.

\begin{lem*}
 Let $U$, $V$ be quasi-compact rigid spaces, and let $\mc{F}\in D_{\mr{zctf}}(U)$, $\mc{G}\in D_{\mr{zctf}}(V)$.
 Let $j\colon U\hookrightarrow X$, $j'\colon V\hookrightarrow Y$ be open immersions of quasi-compact adic spaces,
 and $p_1\colon X\times Y\rightarrow X$, $p_2\colon X\times Y\rightarrow Y$ be projections.
 The morphism induced by the canonical morphism of Corollary {\normalfont\ref{dualhompushcomp}}
 \begin{equation*}
  \mr{R}\Gamma\bigl(X\times_SY,\mb{D}_X(j_!\mc{F})\boxtimes(j'_!\mc{G})\bigr)
   \rightarrow
   \mr{R}\Gamma\bigl(X\times_SY,\Rshom(p_1^*j_!\mc{F},p_2^!j'_!\mc{G})\bigr)
 \end{equation*}
 is an isomorphism.
\end{lem*}
\begin{proof}
 Just as the proof of Lemma \ref{Miedakunn}, we may assume $\mc{F}=\Lambda_X$, $\mc{G}=\Lambda_Y$.
 We have $p_1^*j_!\Lambda_X\cong (j\times\mr{id})_!\Lambda_{U\times Y}$.
 Using Lemma \ref{shomadj}, we have
 \begin{gather*}
  \mb{D}_X(j_!\Lambda_X)\boxtimes(j'_!\Lambda_Y)
   \cong
   \mr{R}j_*\omega_X\boxtimes j'_!\Lambda_Y,\\
  \Rshom(p_1^*j_!\Lambda_X,p_2^!j'_!\Lambda_Y)
  \cong
  \mr{R}(j\times\mr{id})_*(p_2^!j'_!\Lambda_Y).
 \end{gather*}
 Combining with Lemma \ref{Miedakunn}, we have
 \begin{equation*}
  \mr{R}\Gamma\bigl(X\times Y,\mb{D}_X(j_!\Lambda_X)\boxtimes(j'_!\Lambda_Y)\bigr)
   \cong
   \mr{R}\Gamma(U,\omega_U)\otimes^{\mr{L}}\mr{R}\Gamma(Y,j'_!\Lambda_Y).
 \end{equation*}
 Consider the Cartesian diagram
 \begin{equation*}
  \xymatrix{
   U\times Y\ar[r]^-{p_2}\ar[d]_{p_1}&Y\ar[d]^{\pi_Y}\\
  U\ar[r]^-{\pi_U}&\mr{Spa}(k).
   }
 \end{equation*}
 We have
 \begin{align*}
  \mr{R}\Gamma\bigl(X\times_SY,&\Rshom(p_1^*j_!\Lambda_U,p_2^!j'_!\Lambda_V)\bigr)
  \cong
  \mr{R}\Gamma(U\times Y,p_2^!j'_!\Lambda_V)
  \cong
  \mr{R}\pi_{U*}\,\mr{R}p_{1*}p_2^!j'_!\Lambda_V\\
  &\cong
  \mr{R}\pi_{U*}\pi_U^!\mr{R}\pi_{Y*}j'_!\Lambda_V
  \cong
  \mr{R}\pi_{U*}\pi_U^!\mr{R}\Gamma(Y,j'_!\Lambda_V).
 \end{align*}
 Here, the first isomorphism follows by Lemma \ref{shomadj}.
 Since $Y$ is finite dimensional, $\mr{R}\Gamma$ is of finite cohomological dimension, and $\mr{R}\Gamma(Y,j'_!\Lambda_V)$ is bounded.
 Thus, the two cohomology groups match thanks to Lemma \ref{univcoeflem}.
\end{proof}

\subsection{}
\label{locdualiso}
Let $X$ be a quasi-compact taut rigid space.
Let $\overline{X}$ be a proper compactification as an adic space, and assume that the correspondence $\Gamma$ extends as a correspondence
$\overline{\gamma}\colon\overline{\Gamma}\rightarrow\overline{X}\times_S\overline{X}$.
The crucial observation of Mieda is that, {\em under the Mieda condition},
we can take a closed subset $Z$ possessing the following properties (cf.\ right before \cite[Prop 3.23]{M}):
\begin{itemize}
 \item $Z$ can be written as $\bigcup_{i=1}^m W_i\times W'_i$ for some closed constructible subsets $W_i,W'_i$ of $\overline{X}$ such that $W_i\cap W'_i=\emptyset$;

 \item $\overline{\gamma}(\overline{\Gamma})\setminus(X\times X)\subset Z$.
\end{itemize}
Under the Mieda condition, we may localize the isomorphism in the previous lemma as follows:

\begin{lem*}
 Let $\mc{F}$, $\mc{G}\in D^{\mr{b}}_{\mr{zctf}}(X)$.
 The natural morphism induced by the canonical morphism of Corollary {\normalfont\ref{dualhompushcomp}}
 \begin{equation*}
  \mr{R}\Gamma_{\overline{\gamma}(\overline{\Gamma})\cup Z}
   \bigl(\overline{X}\times_S\overline{X},\mb{D}_X(j_!\mc{F})\boxtimes(j_!\mc{G})\bigr)
   \rightarrow
   \mr{R}\Gamma_{\overline{\gamma}(\overline{\Gamma})\cup Z}
   \bigl(\overline{X}\times_S\overline{X},\Rshom(p_1^*j_!\mc{F},p_2^!j_!\mc{G})\bigr)
 \end{equation*}
 is an isomorphism.
\end{lem*}
\begin{proof}
 The proof works as in \cite[Prop 3.23]{M} if we replace \cite[Cor 3.7]{M} by Lemma \ref{dualgl} suitably.
 Let us sketch the argument for the reader's convenience.
 Since $X$ is assumed to be a rigid space, the morphism $\delta\colon\mb{D}_X(j_!\mc{F})\boxtimes(j_!\mc{G})\rightarrow\Rshom(p_1^*j_!\mc{F},p_2^!j_!\mc{G})$
 is an isomorphism on $X\times X$ by Corollary \ref{dualityisom}.
 Thus, $\mr{R}\Gamma_{\overline{\gamma}(\overline{\Gamma})\setminus Z}(\delta)$ is an isomorphism.
 By considering the localization exact sequence, it suffices to show that $\mr{R}\Gamma_Z(\delta)$ is an isomorphism.
 By observing that $\bigcap_{i\in I}W_i\times W'_i=\bigl(\bigcap_{i\in I}W_i\bigr)\times\bigl(\bigcap_{i\in I}W'_i\bigr)$ for any $I\subset\{1,\dots,m\}$,
 we are reduced to showing that $\mr{R}\Gamma_{W_i\times W'_i}(\delta)$ is an isomorphism by using the Mayer-Vietoris sequence.
 The complement of $W_i\times W'_i$ (in $\overline{X}\times\overline{X}$) is $(W_i^{\mr{c}}\times\overline{X})\cup(\overline{X}\times W'^{\mr{c}}_i)$,
 where $(-)^{\mr{c}}$ denotes the complement in $\overline{X}$.
 Since $W_i$ is constructible closed, $W_i^{\mr{c}}$ is quasi-compact by \cite[Rem 3.16]{M}, and similarly for $W'^{\mr{c}}_i$.
 By considering the Mayer-Vietoris sequence again, we are reduced to showing that $\mr{R}\Gamma(U\times V,\delta)$ is an isomorphism
 for some quasi-compact open adic subspaces $U\in\{W_i^{\mr{c}},\overline{X}\}$, $V\in\{W'^{\mr{c}}_i,\overline{X}\}$ of $\overline{X}$,
 and this case follows by Lemma \ref{dualgl}.
\end{proof}

\subsection{Proof of Theorem \ref{singMie}}
\label{proofofLFT}\mbox{}\\
Let $\star=\overline{X}\times\overline{X}$.
We have the following sequence of morphisms
\begin{align}
 \label{corractseq}
 \tag{$\mr{Mor}_{\star}$}
 \mr{R}\mr{Hom}&(q_1^*\mc{F},q_2^!\mc{F})
 \cong
 \mr{R}\Gamma\bigl(W,\gamma^!\Rshom(p_1^*\mc{F},p_2^!\mc{F})\bigr)
 \rightarrow
 \mr{R}\Gamma_{\star}(\overline{X}\times\overline{X},\Rshom(p_1^*j_!\mc{F},p_2^!j_!\mc{F}))\\
 \notag
 &\xleftarrow{\sim}
 \mr{R}\Gamma_{\star}\bigl(\overline{X}\times\overline{X},\mb{D}(j_!\mc{F})\boxtimes(j_!\mc{F})\bigr)
 \xrightarrow{\Delta^*}
 \mr{R}\Gamma_{\star\cap\Delta(\overline{X})}\bigl(\overline{X},\mb{D}(j_!\mc{F})\otimes(j_!\mc{F})\bigr)\\
 \notag
 &\xrightarrow{\mr{ev}}
 \mr{R}\Gamma_{\star\cap\Delta(\overline{X})}(\overline{X},\omega)
 \xrightarrow{\mr{adj}}
 \Lambda.
\end{align}
Thanks to Lemma \ref{locdualiso} (in which we used the Mieda condition), we can take $\star=\overline{\gamma}(\overline{\Gamma})\cup Z$.
The localized sequence $\mr{Mor}_{\overline{\gamma}(\overline{\Gamma})\cup Z}$ computes the local Lefschetz number for $j_!\mc{F}$.
Furthermore, there is a morphism of diagrams $\mr{Mor}_{\overline{\gamma}(\overline{\Gamma})\cup Z}\rightarrow\mr{Mor}_{\mr{Full}}:=\mr{Mor}_{\overline{X}\times\overline{X}}$.
The local Lefschetz number of $j_!\mc{F}$ in $X$ coincides with the local Lefschetz number for $(X,\mc{F})$ because of the following commutative diagram:
\begin{equation*}
 \xymatrix{ 
  \mr{R}\Gamma_{\overline{\gamma}(\overline{\Gamma})\cup Z}\bigl(\overline{X}\times\overline{X},\mb{D}(j_!\mc{F})\boxtimes(j_!\mc{F})\bigr)
  \ar[r]\ar[d]_{(j\times j)^*}&
  \mr{R}\Gamma_{\gamma(\Gamma)\cap\Delta}\bigl(\overline{X},\mb{D}(j_!\mc{F})\otimes(j_!\mc{F})\bigr)
  \ar[r]\ar[d]_{j^*}^{\sim}&
  \mr{R}\Gamma_{\gamma(\Gamma)\cap\Delta}(\overline{X},\omega)
  \ar[d]_{j^*}^{\sim}\\
 \mr{R}\Gamma_{\gamma(\Gamma)\cup Z}\bigl(X\times X,\mb{D}(\mc{F})\boxtimes(\mc{F})\bigr)\ar[r]&
  \mr{R}\Gamma_{\gamma(\Gamma)\cap\Delta}\bigl(X,\mb{D}(\mc{F})\otimes\mc{F}\bigr)\ar[r]&
  \mr{R}\Gamma_{\gamma(\Gamma)\cap\Delta}(X,\omega).\\
 }
\end{equation*}
Thus, we have $\mr{Mor}_{\mr{Full}}(\alpha)=\mr{Lef}(\alpha)$.
To end the proof, we are left to show that the composite of (\ref{corractseq}) coincides with the trace of the action $\alpha_*$.
In view of Corollary \ref{dualhompushcomp} and \ref{dualevcomp}, we have the following commutative diagram:
\begin{equation*}
 \xymatrix{
  \Gamma(\overline{X}^2,\shom(p_1^*\mc{F}',p_2^!\mc{F}'))\ar[d]&
  \Gamma(\overline{X}^2,\mb{D}(\mc{F}')\boxtimes\mc{F}')\ar[r]^-{\Delta^*}\ar[l]_-{\sim}^-{\ref{dualgl}}&
  \Gamma(\overline{X},\mb{D}(\mc{F}')\otimes\mc{F}')\ar[d]\\
 \mr{Hom}\bigl(\Gamma(\overline{X},\mc{F}'),\Gamma(\overline{X},\mc{F}')\bigr)
  &
  \Gamma(\overline{X},\mb{D}(\mc{F}'))\otimes\Gamma(\overline{X},\mc{F}')\ar@{-}[d]^{\sim}\ar[l]\ar[u]_{\sim}&
  \Gamma(\overline{X},\omega_{\overline{X}})\ar[d]^-{\mr{adj}}\\
 &
  \Gamma(\overline{X},\mc{F}')^{\vee}\otimes\Gamma(\overline{X},\mc{F}')\ar[r]^-{\mr{ev}}\ar[lu]&
  \Lambda.
  }
\end{equation*}
Here, $\mr{ev}$ is the evaluation morphism, $\mr{adj}$ is the adjunction morphism, $\mc{F}':=j_!\mc{F}$, $\overline{X}^2=\overline{X}\times\overline{X}$,
and all the functors are derived, even though we omit the symbols $\mr{R}$ and $\mr{L}$.
The composite of the upper horizontal morphisms and the right vertical morphisms is equal to $\mr{Mor}_{\mr{Full}}$.
The composite of the left vertical morphisms and the lower horizontal morphisms is equal to the morphism sending $\alpha$ to $\mr{tr}(\alpha_*)$.
Thus the claim follows.
\qed

\section{Computation of local terms}
\label{sec4}
As in the last section, we keep assuming that the base field $k$ is algebraically closed of characteristic $0$.

\subsection{}
\label{mainloccomp}
One of the goals of this section is to show the following theorem and deduce the main theorem:

\begin{thm*}
 Let $f\colon X\rightarrow X$ be an endomorphism in $\Rig_k$, and take a classical point $x\in\mr{Fix}(f)$.
 Let $\partial_f\colon\mr{C}_{x/X}\rightarrow\mr{C}_{x/X}$ be the induced morphism between the normal cones at $x$.
 Assume that $0$ is the only fixed point of $\partial_f$.
 Then $x$ is an isolated fixed point of $f$.
 Moreover, let $\mc{F}\in D^{\mr{b}}_{\mr{zctf}}(X)$ and let $\alpha$ be an $f$-cohomological correspondence on $\mc{F}$.
 The correspondence $\alpha$ induces an endomorphism $\alpha_x$ on $\mc{F}_x:=i_x^!\mc{F}$, where $i_x\colon x\hookrightarrow X$.
 Then we have $\mr{Lef}_{x}(\alpha)=\mr{Tr}(\alpha_x;\mc{F}_x)$, where $\alpha_x$.
\end{thm*}

\subsection{}
\label{Kunnvan}
An immediate corollary of our K\"{u}nneth formula is the following compatibility of the exterior tensor product and the nearby cycle functor:

\begin{prop*}
 Let $f\colon X\rightarrow\mb{A}^1$, $g\colon Y\rightarrow\mb{A}^1$ be morphisms of rigid spaces in $\Rig$.
 Let $h:=(f\times g)\colon X\times_{\mb{A}^1}Y\rightarrow\mb{A}^1$.
 Then for $\mc{F}\in D_{\mr{zctf}}(X)$, $\mc{G}\in D_{\mr{zctf}}(Y)$ we have the canonical isomorphism
 \begin{equation*}
  \Psi_f(\mc{F})\boxtimes\Psi_g(\mc{G})
   \rightarrow
   \Psi_h\bigl(\mc{F}\boxtimes_{\mb{A}^1}\mc{G}\bigr).
 \end{equation*}
\end{prop*}
\begin{proof}
 The construction of the functor is standard.
 Since the verification is local, we may assume $X$, $Y$ are affinoid.
 By \cite[Prop 3.1]{Zvanish}, both sides are Zariski-constructible.
 Thus, it suffices to check that the induced homomorphism on the stalk at each classical point is an isomorphism.
 Let $x\in X$, $y\in Y$ be classical points.
 We fix functions $\{\alpha_1,\dots,\alpha_n\}$ on $X$ whose zero-set is equal to $x$ (set-theoretically).
 For $\epsilon>0$ and $a\in k$, we put $U_{\epsilon,a}:=\bigl\{z\in X\mid f(z)=a,|\alpha_i(z)|\leq\epsilon\bigr\}$.
 We similarly fix functions $\{\beta_1,\dots,\beta_m\}$ whose zero-set is equal to $y$, and define $V_{\epsilon,a}$ similarly.
 Invoking \cite[Prop 3.8]{Zvanish}, we have $\Psi_f(\mc{F})_x\cong\mr{R}\Gamma(U_{\epsilon,a},\mc{F})$, $\Psi_g(\mc{G})_y\cong\mr{R}\Gamma(V_{\epsilon,a},\mc{G})$
 for small enough $\epsilon$ and $a$ close enough to $0$.
 Now, the zero-set of the functions $\{\alpha_1,\dots,\alpha_n,\beta_1,\dots,\beta_m\}$ on $X\times_{\mb{A}^1}Y$ is equal to $(x,y)\in X\times_{\mb{A}^1}Y$.
 We define $W_{\epsilon,a}$ in $X\times_{\mb{A}^1}Y$ using these functions.
 By construction, we have $W_{\epsilon,a}\cong U_{\epsilon,a}\times V_{\epsilon,a}$.
 Thus, the result follows by the K\"{u}nneth formula , namely Proposition \ref{Miedakunn}.
\end{proof}

\begin{rem*}
 This proposition answers the K\"{u}nneth part of Question (2) in Introduction of \cite{Zvanish}.
\end{rem*}

\subsection{}
\label{defcatdef}
We wish to show the compatibility of the local Lefschetz number and the specialization functor.
One way to establish this is to copy \cite{V} taking into account the K\"{u}nneth formula for the specialization functor
which can be deduced immediately from Proposition \ref{Kunnvan}.
Even though it is essentially the same, a more modern way is to use the interpretation of Lu-Zheng, and discuss similarly as \cite[Construction 3.3]{LZ}.
To do this, we need to define the 2-category of ``deformations''.

We define the 2-category of {\em deformations} as follows.
Let $\mb{D}:=\mr{Spa}(k\left<t\right>)$, and $\mb{D}^{\times}:=\mb{D}\setminus\{0\}$.
Let $\pi\colon\Rig_k\rightarrow\Rig_{/\mb{D}}$ be the functor sending $X$ to $X\times\mb{D}$.
Consider the category $\mr{Fun}(\Delta^1,\Rig_{/\mb{D}})\times_{\mr{ev}_1,\Rig_{/\mb{D}},\pi}\Rig_k$, where $\mr{ev}_1$ is the
evaluation functor at the vertex $1\in\Delta^1$.
This is the category whose objects are triple $(\mc{X},X,\alpha)$ where
$\alpha\colon\mc{X}\rightarrow X\times\mb{D}$ in $\Rig_{/\mb{D}}$.
The category of deformations $\Def$ is the full subcategory spanned by objects
$(\mc{X},X,\alpha)$ such that $\alpha\times_{\mb{D}}\mb{D}^{\times}$ is an isomorphism.
The category $\Def$ admits fiber products with which $\Def$ becomes a symmetric monoidal category.
We have the symmetric monoidal functor $I\colon\Def\rightarrow\Rig_k$ sending the object $(\mc{X},X,\alpha)$ to $X$.

For a category $\mc{C}$, let $\Corr(\mc{C})$ denotes the $2$-category of correspondences.
The functor $I$ induces the $2$-functor $\Corr(\Def_k)\rightarrow\Corr(\Rig_k)$ which we abusively denote by $I$.
Recall that we have the right-lax symmetric monoidal 2-functor $D\colon\Corr(\Rig_k)\rightarrow\Cat^{\mr{co}}$ sending $X$ to $D(X)$.
Composing these functors, we get the 2-functor $D\circ I\colon\Corr(\Def_k)\rightarrow\Cat^{\mr{co}}$.
We perform the Grothendieck construction (cf.\ \cite[Construction 1.10]{LZ}) to obtain the $2$-category $\Coh\Def_k$.
The object of this $2$-category consists of quadruples $(\mc{X},X,\alpha,\mc{F})$ where $(\mc{X},X,\alpha)\in\Def$ and $\mc{F}\in D(X)$.
A morphism is given by a cohomological correspondence on the level of $X$.
In view of \cite[Construction 1.15]{LZ}, we have the symmetric monoidal functor $\Coh\Def_k\rightarrow\Coh\Rig_k$.

\begin{lem*}
 Let $(\mc{X},X,\alpha,\mc{F})$ be an object of $\Coh\Def_k$ such that $\mc{F}$ belongs to $D_{\mr{zctf}}(X)$.
 Then it is dualisable in $\Coh\Def_k$.
\end{lem*}
\begin{proof}
 This is formally follows from the fact that any object of $\Corr(\Def\Rig)$ is dualisable, $I\colon\Corr(\Def\Rig)\rightarrow\Corr(\Rig)$ is monoidal,
 and Theorem \ref{dualobjpoin}.
 The details is left to the reader.
\end{proof}

\subsection{}
\label{Defpairsp}
Now, consider the functor $P\colon\Def\rightarrow\Rig$ sending $(\mc{X},X,\alpha)$ to $\mc{X}\times_{\mb{D}}\{0\}$.
The functor is monoidal.
This induces the 2-functor $\Corr\Def\rightarrow\Corr\Rig$, and defines a 2-functor $P\circ\mc{D}$.
Let $\Sp\Def$ be the Grothendieck construction of $P\circ\mc{D}$.
Informally, this is the category of quadruples $(\mc{X},X,\alpha,\mc{G})$ such that $(\mc{X},X,\alpha)\in\Def$ and $\mc{G}\in D(\mc{X}\times_{\mb{D}}\{0\})$.
Let us construct the $2$-functor $\Psi\colon\Coh\Def\rightarrow\Sp\Def$.
We define $\Psi(\mc{X},X,\alpha,\mc{F}):=\bigl(\mc{X},X,\alpha,\mr{sp}_{\mc{X}}(\mc{F})\bigr)$,
where $f\colon\mc{X}\rightarrow\mb{D}$ is the structural morphism and $\mr{sp}_{\mc{X}}(\mc{F}):=\Psi_f(\alpha^*(\mc{F}\boxtimes\Lambda_{\mb{D}}))$.
It is straightforward to assign morphisms similarly to \cite[Construction 3.3]{LZ}, as well as the $2$-morphisms.

Unlike the scheme case, we only have the K\"{u}nneth formula for the nearby cycle functor for Zariski-constructible complexes.
Thus, we need to consider the full subcategory $\Coh\Def_{\mr{zctf}}$ of $\Coh\Def$ spanned by the objects
$(\mc{X},X,\alpha,\mc{F})$ such that $\mc{F}\in D_{\mr{zctf}}(X)$.
Then the composite $\Coh\Def_{\mr{zctf}}\subset\Coh\Def\xrightarrow{\Psi}\Sp\Def$ is a monoidal by Proposition \ref{Kunnvan}.
By \cite[Rem 1.9]{LZ}, we get the following compatibility:

\begin{prop*}
 Let $(\mc{X},X,\alpha)\xleftarrow{(p_{\mc{X}},p)}(\mc{W},W,\beta)\xrightarrow{(q_{\mc{X}},q)}(\mc{X},X,\alpha)$ be a correspondence in $\Def$.
 Let $p':=p_{\mc{X}}\times_{\mb{D}}\{0\}$, $q':=q_{\mc{X}}\times_{\mb{D}}\{0\}$.
 For $\mc{F}\in D_{\mr{zctf}}(X)$, $(\mc{X}\times_{\mb{D}}\{0\},\mr{sp}_{\mc{X}}(\mc{F}))$ is dualisable in $\Coh\Rig$, and we have the following diagram commutes:
 \begin{equation*}
  \xymatrix@C=70pt{
   \mr{R}\mr{Hom}(p^*\mc{F},q^!\mc{F})\ar[d]\ar[r]^-{\mr{Tr}_W}&
   \mr{R}\Gamma(F,\omega_F)\ar[d]\\
  \mr{R}\mr{Hom}\bigl(p'^*\mr{sp}_{\mc{X}}(\mc{F}),q'^!\mr{sp}_{\mc{X}}(\mc{F})\bigr)\ar[r]^-{\mr{Tr}_{\mc{W}_0}}&
   \mr{R}\Gamma(F_0,\omega_{F_0}).
   }
 \end{equation*}
 Here, $\mc{W}_0:=\mc{W}\times_{\mb{D}}\{0\}$, $F=W\times_{X\times X,\Delta}X$, and $F_0:=(\mc{W}\times_{\mc{X}\times\mc{X},\Delta}\mc{X})\times_{\mb{D}}\{0\}$.
\end{prop*}

\subsection{}
\label{sptrcomp}
Let $X$ be a rigid space in $\Rig$, and $Z\hookrightarrow X$ is a closed immersion of rigid spaces.
Analogous to the scheme case, Zhou \cite[Def-Lem 5.1]{Z} introduced the specialization functor,
\begin{equation*}
 \mr{sp}\colon D^{(\mr{b})}_{\mr{zc}}(X)\rightarrow D_{\mr{zc}}^{(\mr{b})}(\mr{C}_{Z/X}),
\end{equation*}
where $\mr{C}_{Z/X}$ denotes the normal cone.
Let us recall the definition.
Given the closed immersion, we may construct the ``deformation to normal cone'' $\mr{M}_{Z/X}\rightarrow\mb{D}$ similarly to the scheme case (cf.\ \cite[Def-Lem 5.1]{Z}).
The deformation space is equipped with the morphism $\alpha\colon \mr{M}_{Z/X}\rightarrow X\times\mb{D}$ which is isomorphic over $\mb{D}^{\times}$
and the fiber over $0$ is the cone $\mr{C}_{Z/X}$.
Thus, the triple $(\mr{M}_{Z/X},X,\alpha)$ gives rise to an object of $\Def$.
Then $\mr{sp}_{Z/X}$ defined by Zhou is exactly the same as $\mr{sp}_{\mr{M}_{Z/X}}$ we introduced in \ref{Defpairsp}.
We need the following particular case of the previous proposition:

\begin{cor*}
 Let $X$ be an object in $\Rig$ and assume we are given an endomorphism $f$ on $X$.
 Let $Z$ be a connected component of the ``fixed-point-space'' $\mr{Fix}(f):=X\times_{\Delta,X\times X,(\mr{id}\times f)}X$.
 Then we have the induced endomorphism $\mr{C}_f\colon \mr{C}_{Z/X}\rightarrow \mr{C}_{Z/X}$ of cones over $Z$.
 Let $\mc{F}\in D_{\mr{zctf}}(X)$.
 Then the following diagram commutes:
 \begin{equation*}
  \xymatrix@C=70pt{
   \mr{R}\Hom(\mc{F},f^!\mc{F})\ar[r]^-{\mr{Tr}_f}\ar[d]&\mr{R}\Gamma(\mr{Fix}(f),\omega)\ar[d]\\
  \mr{R}\Hom\bigl(\mr{sp}_{Z/X}(\mc{F}),\mr{C}_f^!\mr{sp}_{Z/X}(\mc{F})\bigr)\ar[r]^-{\mr{Tr}_{\mr{C}_f}}&
   \mr{R}\Gamma\bigl(\mr{Fix}(\mr{C}_f),\omega\bigr).
   }
 \end{equation*}
\end{cor*}

\subsection{}
\label{conormaldef}
A theory of monodromic sheaves for $\Lambda$-modules on rigid spaces is developed in \cite[\S3]{Z}.
Let $X$ be a {\em quasi-compact} rigid space, and let $C$ be a cone over $X$.
For an integer $n>0$, we have the action $\theta(n)\colon C\times\mb{A}^1\rightarrow C$ sending $(c,\lambda)$ to $\lambda^n\cdot c$, and denote $\theta(1)$ by $\theta$.
What we need to know about monodromic sheaf is that giving a monodromic sheaf on $C$
is equivalent to giving a $\theta(n)|_{\Gm}$-equivariant sheaf on $C$ for some integer $n>0$ (cf.\ \cite[Cor 3.4]{Z}).
We notice that for the argument of the equivalence of Zhou (which goes back to an idea of Verdier), $\Lambda$ being {\em finite} is crucial.
The following lemma is an rigid-version of \cite[Prop 3.6]{V2}, whose proof is essentially the same:

\begin{lem*}
 Let $f$, $g$ be endomorphisms of $C$, $X$ respectively such that $f|_X=g$.
 We have the endomorphism $C\times\mb{A}^1\rightarrow C\times\mb{A}^1$ sending $(c,u)$ to $(\theta(f(c),u),u)$ which we denote by $\theta\circ f$.
 Assume that there exists an open connected subspace $U\subset\mb{A}^1$ containing $0,1\in\mb{A}^1$ such that the induced morphism
 $\mr{Fix}(g)\times U\rightarrow\mr{Fix}(\theta\circ f)\times_{\mb{A}^1}U$ induces an isomorphism on the associated reduced rigid spaces.
 Now, let $\mc{F}\in D_{\mr{zctf}}(C)$ be a {\em monodromic} complex such that $i^!\mc{F}=0$, where $i\colon X\hookrightarrow C$ is the zero-section.
 Assume that $\mc{F}$ is endowed with a $w$-cohomological correspondence $\alpha$.
 Then $\mr{Tr}_f(\alpha)=0$ in $\mr{H}^0(\mr{Fix}(f),\omega_{\mr{Fix}(f)})$.
\end{lem*}
\begin{proof}
 We denote $\mb{A}^1$ by $\mb{A}$, and denote the projection $Z\times\mb{A}\rightarrow Z$ by $\mr{pr}_Z$ for a rigid space $Z$.
 We may take an integer $n>0$ and an isomorphism $\eta\colon\mr{pr}_C^*\mc{F}\cong\theta(n)^*\mc{F}$ over $\Gm$.
 Put $w\colon W:=X\xrightarrow{(\mr{id},f)} X\times X$, and $\widetilde{W}:=W_{\mb{A}}:=W\times\mb{A}$.
 Let $q_1$ be the composite $\widetilde{W}\xrightarrow{\mr{pr}_W}W\xrightarrow{w_1}C$,
 and $q_2$ to be the composite $\widetilde{W}\xrightarrow{w_2\times\mr{id}}C\times\mb{A}\xrightarrow{\theta(n)}C$.
 Viewing $\widetilde{W}$ as a rigid space over $\mb{A}$, $q_1$, $q_2$ extends naturally to morphism $\widetilde{w}_1,\widetilde{w}_2\colon\widetilde{W}\rightarrow C\times\mb{A}$.
 These morphisms define a correspondence $\widetilde{w}:=(\widetilde{w}_1,\widetilde{w}_2)\colon\widetilde{W}\rightarrow(C_{\mb{A}})\times_{\mb{A}}(C_{\mb{A}})$ over $\mb{A}$.
 We put $v:=(w_1,\iota\circ z\circ w_2)\colon W\rightarrow C\times C$, where $z\colon C\rightarrow X$ is the projection and $\iota\colon X\hookrightarrow C$ is the zero section.
 Note that $v=\widetilde{w}\times_{\mb{A}}\{0\}$ and $w=\widetilde{w}\times_{\mb{A}}\{1\}$.

 Consider the pullback $\mc{F}_{\mb{A}}:=\mr{pr}_C^*\mc{F}$.
 Let us define a $\widetilde{w}$-cohomological correspondence on $\mc{F}_{\mb{A}}$.
 Let us consider the following commutative diagram:
 \begin{equation*}
  \xymatrix{
   W\times_{\mb{A}}\{0\}\ar@{^{(}->}[d]_{k}\ar[r]^-{v_2}&C\times\{0\}\ar@{^{(}->}[d]^{k'}
   \\
  \widetilde{W}\ar[r]^-{\widetilde{w}_2}&C\times\mb{A}
   }
 \end{equation*}
 Since $v_2$ factors through $X$, we have $k^!\widetilde{w}_2^!\mc{F}_{\mb{A}}\cong v_2^!k'^!\mc{F}_{\mb{A}}=0$ by the assumption that $i^!\mc{F}=0$.
 Let $j\colon\widetilde{W}\times_{\mb{A}}\Gm\hookrightarrow\widetilde{W}$.
 This implies that the canonical morphism $\widetilde{w}_2^!\mc{F}_{\mb{A}}\rightarrow\mr{R}j_*j^*(\widetilde{w}_2^!\mc{F}_{\mb{A}})$ is an isomorphism.
 Then we have
 \begin{align*}
  \widetilde{\alpha}\colon
  \widetilde{w}_1^!\mc{F}_{\mb{A}}
  \cong
  \mr{pr}_W^*w_1^*\mc{F}
  &\xrightarrow{\alpha}
  \mr{pr}_W^*w_2^!\mc{F}
  \xrightarrow[\star]{\sim}
  (w_2\times\mr{id})^!\mr{pr}_C^*\mc{F}
  \rightarrow
  \mr{R}j_*\bigl((w_2\times\mr{id})^!(\mr{pr}_C|_{\Gm})^*\mc{F}\bigr)
  \\
  &\xrightarrow[\sim]{\eta}
   \mr{R}j_*\bigl((w_2\times\mr{id})^!(\theta(n)|_{\Gm})^*\mc{F}\bigr)
  =
   \mr{R}j_*\bigl(\widetilde{w}_2^!\mc{F}_{\mb{A}}|_{\widetilde{W}\times_{\mb{A}}\Gm}\bigr)
  \xleftarrow[\sim]{}
  \widetilde{w}_2^!\mc{F}_{\mb{A}},
 \end{align*}
 where the isomorphism $\star$ follows by Lemma \ref{shrbox}.
 The fiber of $\widetilde{\alpha}$ over $0\in\mb{A}$ defines a $v$-cohomological correspondence $\beta$ which is equal to $0$ in the group $\mr{Hom}(v_1^*\mc{F},v_2^!\mc{F})$,
 and the fiber over $1\in\mb{A}$ is equal to $\alpha$.

 Since $\mc{F}$ is dualisable over $\mr{Spa}(k)$ by Theorem \ref{dualobjpoin}, $\mc{F}_{\mb{A}}$ is dualisable over $\mb{A}$ by the argument following Theorem \ref{dualobjpoin},
 and we may apply Lu-Zheng's pullback continuity (cf.\ \cite[Proof of Prop 2.26]{LZ}).
 Namely, we have the following commutative diagram:
 \begin{equation*}
  \xymatrix{
   \mr{Hom}(v_1^*\mc{F},v_2^!\mc{F})
   \ar[d]^-{\mr{Tr}_{\widetilde{W}\times_\mb{A}\{0\}}}
   &
   \mr{Hom}(\widetilde{w}_1^*\mc{F},\widetilde{w}_2^!\mc{F})
   \ar[l]
   \ar[r]
   \ar[d]^-{\mr{Tr}_{\widetilde{W}/\mb{A}}}
   &
   \mr{Hom}(w_1^*\mc{F},w_2^!\mc{F})
   \ar[d]^-{\mr{Tr}_W}
   \\
  \mr{H}^0(F_0,\omega)
  &
  \mr{H}^0\bigl(\widetilde{F}\times U,
  \omega_{\widetilde{F}\times U/U}\bigr)
  \ar[l]
  \ar[r]
  &
  \mr{H}^0(F_1,\omega)
  \\
  \mr{H}^0\bigl(\mr{R}\Gamma(F_0,\omega)\otimes^{\mr{L}}\mr{R}\Gamma(*)\bigr)
  \ar[u]_-{\sim}\ar[d]^{\sim}
  &
  \mr{H}^0\bigl(\mr{R}\Gamma(\widetilde{F},\omega)\otimes^{\mr{L}}\mr{R}\Gamma(U)\bigr)
  \ar[l]^-b
  \ar[r]_-a
  \ar[u]_-{\sim}^-{\star}
  \ar[d]
  &
  \mr{H}^0\bigl(\mr{R}\Gamma(F_1,\omega)\otimes^{\mr{L}}\mr{R}\Gamma(*)\bigr)
  \ar[u]_-{\sim}\ar[d]^{\sim}
  \\
  \mr{H}^0\bigl(\mr{R}\Gamma(F_0,\omega)\otimes^{\mr{L}}\mr{H}^0\Gamma(*)\bigr)
  &
  \mr{H}^0\bigl(\mr{R}\Gamma(\widetilde{F},\omega)\otimes^{\mr{L}}\mr{H}^0\Gamma(U)\bigr)
  \ar[r]^-{\sim}\ar[l]_-{\sim}
  &
  \mr{H}^0\bigl(\mr{R}\Gamma(F_1,\omega)\otimes^{\mr{L}}\mr{H}^0\Gamma(*)\bigr)
  }
 \end{equation*}
 Here, $\widetilde{F}:=\mr{Fix}(\widetilde{W})$, $F_i:=\mr{Fix}(\widetilde{W}\times_{\mb{A}}\{i\})$, and $*=\mr{Spa}(k)$.
 Here, the morphism $\star$ is an isomorphism by Lemma \ref{shrbox} and the K\"{u}nneth formula.
 Thus, we have
 $\mr{Tr}_W(\alpha)=\mr{Tr}_{\widetilde{W}\times_{\mb{A}}\{0\}}(\beta)=0$.
 Thus, we conclude the proof of the lemma.
\end{proof}

\subsection{Proof of Theorem \ref{mainloccomp}}\mbox{}\\
First, let us show that the fixed point is isolated.
Let $F:=\mr{Fix}(f)\hookrightarrow X$ be the closed immersion.
By assumption $x\in F$.
This induces the closed immersion $\mr{C}_{x/F}\hookrightarrow\mr{C}_{x/X}$.
The closed subspace $\mr{C}_{x/F}$ is stable under the endomorphism $\partial_f$.
Since $F$ is the fixed-point locus, the restriction of $\partial_f$ to $\mr{C}_{x/F}$ is the identity.
On the other hand, the fixed-point locus of $\mr{C}_{x/X}$ is $0$ by assumption, so $\mr{C}_{x/F,\mr{red}}=\{0\}$.
Shrinking $F$ around $x$, write $F=\mr{Spa}(A)$, and $\mf{m}\subset A$ be the maximal idea defining $x$.
Then $\mr{C}_{x/F}=\mr{Spa}(\bigoplus_{n\geq0}\mf{m}^n/\mf{m}^{n+1})$.
By \cite[Ch 6, 6.1.2, Cor 3]{BGR} applied to the zero-ideal of the $p$-adic completion of $B:=\bigoplus\mf{m}^n/\mf{m}^{n+1}$, $B$ is finite over $A/\mf{m}$.
Thus, $\mf{m}^n=\mf{m}^{n+1}$ for some $n>0$.
Since $A$ is noetherian, there exists $f\in A\setminus\mf{m}$ such that $A_f$ is artinian.
Thus, $D(f)\cap F=\{x\}$ as sets, and $x$ is an isolated fixed point.

Now, in this case, $x:=\mr{Fix}(f)=\mr{Fix}(\mr{C}_f)$ as sets, and the right vertical morphism of Corollary \ref{sptrcomp} is an isomorphism.
Let $i\colon x\hookrightarrow X$ be the closed immersion and $j\colon X\setminus\{x\}\hookrightarrow X$ be the open immersion.
Consider the localization triangle $i_*i^!\mc{F}\rightarrow\mc{F}\rightarrow\mr{R}j_*j^*\mc{F}\xrightarrow{+}$.
The $f$-cohomological correspondence $\mc{F}\rightarrow f^!\mc{F}$ induces that of $i_*i^!\mc{F}$, $\mr{R}j_*j^*\mc{F}$.
In this setting, we have the additivity of the trace, namely $\mr{Tr}_{x,\mc{F}}(\alpha)=\mr{Tr}_{x,i_*i^!\mc{F}}(\alpha)+\mr{Tr}_{x,\mr{R}j_*j^*\mc{F}}(\alpha)$.
This is not straightforward, but standard, and we only need to copy the argument of \cite[Prop 1.5.10]{V}.
We leave the details to the readers.
We have $\mr{Lef}_x(i_*i^!\alpha)=\mr{Tr}(\alpha_x;i^!\mc{F})$, and it remains to show that $\mr{Lef}_x(\mr{R}k_*j^*\alpha)=0$.
From now on we assume $i^!\mc{F}=0$.
By \cite[Def-Lem 5.1]{Z} shows that $\mr{sp}_{x/X}(\mc{F})$ is a monodromic complex.
Let $i'\colon x\hookrightarrow \mr{C}_{x/X}$ be the zero-section.
We have $i'^!\mr{sp}_{x/X}\mc{F}\cong i^!\mc{F}\cong0$ where the first isomorphism follows by \cite[Lem 5.3]{Z}.
Thus, it suffices to show the theorem when $X$ is a cone over $x$, and $\mc{F}$ is a monodromic complex (such that $i^!\mc{F}=0$).
We wish to apply Lemma \ref{conormaldef} to conclude.
For this, it remains to construct $U$ in the statement of the lemma.
Let $\mr{T}_{x/X}$ be the tangent space.
Then $\mr{C}_{x/X}\subset\mr{T}_{x/X}$ and $\mr{C}_{x/X}$ spans $\mr{T}_{x/X}$.
Let $\{v_1,\dots,v_r\}$ be the set of eigenvectors of the linear endomorphism $\partial_f$ on $\mr{T}_{x/X}$.
Let $e_i\in k$ be the eigenvalue of $v_i$.
We put
\begin{equation*}
 U:=\mb{A}^1\setminus\{\lambda\in k\mid\mbox{there exists $i$ such that $\lambda e_i=1$ and $\lambda v_i\in\mr{C}_{x/X}$}\}.
\end{equation*}
By assumption of the theorem, no $e_i$ is equal to $1$, and $U$ does not contain $1$.
This enables to apply the lemma to conclude the proof of the theorem.
\qed

\begin{rem*}
 \label{proofofVarrem}
 Assume $0$ is the only fixed point of the action of $\mr{d}f$ on the tangent space $\mr{T}_{x/X}$.
 Since $\mr{C}_{x/X}\rightarrow\mr{T}_{x/X}$ is the closed immersion, $0$ is the only fixed point of the action of $\partial_f$ on $\mr{C}_{x/X}$,
 and thus $x$ is an isolated point in $\mr{Fix}(f)$.
 Furthermore, the point is in fact reduced.
 Indeed, since $\mr{T}_{x/X}=\mr{Spa}(\mr{Sym}(\mf{m}/\mf{m}^2))$ using the notation of the first paragraph of the proof above,
 we may show that $\mf{m}/\mf{m}^2=0$ using the same argument.
 By Nakayama's lemma, we have $\mf{m}=0$ as required.
\end{rem*}

\subsection{Proof of Theorem in Introduction}
\label{proofmain}
\mbox{}\\
It suffices to show the theorem by replacing the coefficient ring $\mb{Q}_{\ell}$ by $\Lambda$ and $D^{\mr{b}}_{\mr{zc}}$ by $D^{\mr{b}}_{\mr{zctf}}$.
We first show that $\mr{Lef}_x(\alpha)=\mr{Tr}\bigl(i_x^*\alpha; i_x^*\mc{F}\bigr)$.
Since $\mr{T}_{x/\mr{Fix}(f)}=\ker(1-\mr{d}f_x)=0$, $x$ is an isolated reduced point of $\mr{Fix}(f)$ by Remark \ref{proofofVarrem}.
By \'etaleness, $\partial f$ is an automorphism of $\mr{C}_{x/X}$.
Moreover,
\begin{equation*}
 \mr{Fix}((\partial f)^{-1})
  =\mr{Fix}(\partial f)
  =\mr{C}_{x/X}\cap\ker(1-\mr{d}f_x)
  =\{0\}. 
\end{equation*}
By Corollary \ref{sptrcomp}, $\mr{Lef}_x(\alpha)$ is the local term at $0$ of the cohomological correspondence
\begin{equation*}
  \mr{sp}_{x/X}\alpha\colon
   \mr{sp}_{x/X}\mathcal F
   \rightarrow
   (\partial f)^*\mr{sp}_{x/X}\mc{F}. 
\end{equation*}
After shrinking the source around $x$, we may assume that $f^{-1}(x)=\{x\}$.
The formation of the deformation to the normal cone commutes with \'etale base change.
By \cite[Lemma 2.12(1)]{Zvanish} and \cite[Lemma 5.3]{Z}, the canonical isomorphism $i_0^*\mr{sp}_{x/X}\mc{F}\cong i_x^*\mc{F}$
identifies $i_0^*\mr{sp}_{x/X}\alpha$ with $i_x^*\alpha$.
By \cite[Lemmas 5.5 and 5.6]{Zvanish}, both $\mr{sp}_{x/X}\mc{F}$ and its Verdier dual are locally of finite Tor-amplitude.
Since they are monodromic by \cite[Definition-Lemma 5.1 and Corollary 3.9(2)]{Z}, their boundedness follows from their boundedness in a neighborhood of the origin.
Note that the categorical trace of an endomorphism in a symmetric monoidal 2-category is the same as that of the dual.
By the description of dual in Theorem \ref{dualobjpoin}, we have
\begin{equation*}
  \mr{Lef}_0(\mr{sp}_{x/X}\alpha)
   =\mr{Lef}_0\bigl(\mb{D}(\mr{sp}_{x/X}\alpha)\bigr),
\end{equation*}
where the right-hand side is the local term of the dual correspondence on the transpose of the graph of $\partial f$.
Since $\partial f$ is an automorphism of cones, under the canonical identification $\mr{C}_{0/\mr{C}_{x/X}}\cong \mr{C}_{x/X}$,
we have $\partial\bigl((\partial f)^{-1}\bigr)=(\partial f)^{-1}$.
Applying Theorem \ref{mainloccomp} to the dual correspondence and using
$i_0^!\mb{D}\mr{sp}_{x/X}\mc{F}\cong\mb{D}(i_x^*\mc{F})$, we obtain
\begin{equation*}
  \mr{Lef}_x(\alpha)
   =\mr{Tr}\bigl(\mb{D}(i_x^*\alpha);\mb{D}(i_x^*\mc{F})\bigr)
   =\mr{Tr}\bigl(i_x^*\alpha; i_x^*\mc{F}\bigr),
\end{equation*}
and the claim follows.

Now, let us finish the proof.
We have already seen that $\mr{Fix}(f)$ is reduced and isolated.
By quasi-compactness, $\mr{Fix}(f)$ is finite \'etale over $k$.
Let $j\colon W\hookrightarrow X$ be the inclusion.
Since $f^{-1}(W)=W$, we have the correspondence $j_!\mc{F}\xrightarrow{\sim}f^*j_!\mc{F}$.
This induces the endomorphism $(f|_W)_!$ on $\mr{R}\Gamma_{\mr{c}}(X,j_!\mc{F})\cong\mr{R}\Gamma_{\mr{c}}(W,\mc{F})$ by \ref{coractcoh}.
By Theorem \ref{singMie} and the computation of the local Lefschetz contributions above, we have the equalities
\begin{equation*}
 \mr{Tr}\bigl((f|_W)_!;\mr{R}\Gamma_{\mr{c}}(W,\mc{F})\bigr)
  =\sum_{x\in\mr{Fix}(f)(k)}\mr{Tr}\bigl(\mr{id}; i_x^*j_!\mc{F}\bigr)
  =\sum_{x\in\mr{Fix}(f)(k)}\mr{Tr}(\alpha_x;\mc{F}_x)
\end{equation*}
in $\Lambda$.
This proves the statement. 
\qed

\noindent
Tomoyuki Abe:\\
Kavli Institute for the Physics and Mathematics of the Universe (WPI)\\
The University of Tokyo\\
5-1-5 Kashiwanoha,  
Kashiwa, Chiba, 277-8583, Japan\\
e-mail: {\tt tomoyuki.abe@ipmu.jp}
\bigskip

\noindent
Hongjie Yu:\\
Morningside Center of Mathematics\\
Academy of Mathematics and Systems Science, Chinese Academy of Sciences\\
Zhongguancun East Road 55, Beijing 100190, China\\
e-mail: {\tt hongjie.yu@amss.ac.cn}

\end{document}